\documentclass[12pt,a4paper]{article}
\usepackage[margin=2.5cm]{geometry}
\usepackage{amsmath,amssymb,amsthm,mathtools}
\usepackage{enumitem}
\usepackage{booktabs}
\usepackage{graphicx}
\usepackage{hyperref}

\newtheorem{theorem}{Theorem}[section]
\newtheorem{proposition}[theorem]{Proposition}
\newtheorem{lemma}[theorem]{Lemma}
\newtheorem{corollary}[theorem]{Corollary}

\newtheorem{remark}[theorem]{Remark}

\newtheorem{assumption}[theorem]{Assumption}

\newcommand{\R}{\mathbb R}
\newcommand{\C}{\mathbb C}
\newcommand{\Z}{\mathbb Z}
\newcommand{\N}{\mathbb N}

\newcommand{\ii}{\mathrm i}
\newcommand{\dd}{\,\mathrm d}
\newcommand{\norm}[1]{\left\|#1\right\|}
\newcommand{\abs}[1]{\left|#1\right|}
\newcommand{\inner}[2]{\left\langle #1,#2\right\rangle}
\newcommand{\Rea}{\operatorname{Re}}
\newcommand{\Ima}{\operatorname{Im}}
\newcommand{\dist}{\operatorname{dist}}
\newcommand{\diag}{\operatorname{diag}}
\newcommand{\adj}{\operatorname{adj}}
\newcommand{\Ker}{\operatorname{Ker}}

\newcommand{\cpsi}{c_\psi}
\newcommand{\cphi}{c_\varphi}
\newcommand{\vtheta}{\vartheta}

\newcommand{\hatg}{\widehat g}
\newcommand{\len}{\ell}

\title{Weighted resolvent peaks and non-resonant caps for coupled contraction
semigroups\thanks{This work is supported by NSFC (12671232).}}
\author{Jun Zhou\thanks{Email: jzhou@swu.edu.cn}\\
\small School of Mathematics and Statistics, Southwest University,\\
\small Chongqing 400715, People's Republic of China}
\date{}
\allowdisplaybreaks
\hypersetup{hidelinks}

\begin{document}
\maketitle

\begin{abstract}
Resolvent bounds for coupled contraction semigroups are usually assembled from global
envelopes of the component subsystems. When growth is carried by resonance peaks,
such envelopes conflate peak height with peak width and density. We prove a weighted
resolvent theorem for unbounded operator pencils. After elimination of one component the
resolvent is factored through an operator pencil $S(s)$ on a port space, with $s$ the
spectral parameter; the port space may be infinite dimensional and the weight $W$ need
not commute with the generator. If $S(s)$ is coercive at a resonance except in one
direction, the peak height is the reciprocal of that coercivity constant, and a
non-resonant part caps the peak. The sharp weighted exponent can be interpolated with a
coarse unweighted one along the Hilbert scale $D(W^\rho)$, $0\le\rho\le1$; the
finite-dimensional determinant criterion is recovered as a corollary, and an
infinite-port example with non-normal coupling is given. The theorem is applied to two
models of different coupling type. For the flat-memory thermoviscoelastic Timoshenko
system with a step kernel in a normalised regime of small mass, which is coupled in the
interior and is not a boundary-node instance, an explicit determinant expansion yields a
nonzero constant $c^\ast$ determined by the constitutive coefficients; hence the peak law
$(d_n+n^{-2})^{-1}$, where $d_n$ is the distance of the $n$-th resonance from the memory
lattice, and the resolvent exponent $\min\{\beta_\ast,2\}$, with $\beta_\ast$ the
Diophantine exponent of the wave speed relative to that lattice; the peaks are sparse in
frequency. For the star-shaped wave--heat networks of Nicaise, Paunonen and Seifert, a
genuine instance of the boundary-node framework, we compute the heat transfer function
$P_2(\lambda)=\tanh\sqrt\lambda/\sqrt\lambda$ of the spectral parameter $\lambda$ and the
harmonic reduction explicitly, replace the zero-measure constant-type hypothesis by a
full-measure one, and obtain a two-sided estimate for the reduced resolvent. Writing
$\omega$ for the frequency and $\delta$ for the distance to the nearest double pole,
this resolvent grows at least like $\omega^{1/2}$ at every undamped eigenvalue, with a
matching local two-sided estimate, while the capped law $\min\{\delta^{-1},\omega^{1/2}\}$
holds only in a near-double-pole window. We do not establish a transfer of this growth to
the full resolvent; the global decay rate still comes from the transfer estimate. The
model-specific inputs are set side by side, and three qualitative numerical illustrations
are reported: the Diophantine input, the reduced resolvent at an exceptional mode, and a
time-domain simulation of the full coupled PDE.
\end{abstract}
\medskip



\section{Introduction}

The asymptotic theory of $C_0$-semigroups separates a functional-analytic translation
from a model-specific estimate. On a Hilbert space, uniform exponential stability is
equivalent to boundedness of the resolvent on $\ii\R$, while a growth bound
$\|(\ii s-A)^{-1}\|=O(|s|^\alpha)$ implies $\|T(t)z_0\|=o(t^{-1/\alpha})$ for classical
data; see \cite[Thm.~4.1]{NPS}, \cite{BattyDuyckaerts,BorichevTomilov} and the surveys
\cite{ArendtBatty,BattyChillTomilov,Rozendaal,ChillPaunonenSeifertTomilov}. The translation
is optimal \cite[Rem.~4.2]{NPS}, and its fine scales are well understood
\cite{ChillPaunonenSeifertTomilov}. For a concrete generator the problem is therefore the
resolvent estimate on $\ii\R$. Global frequency envelopes are conservative when growth is
carried by isolated peaks; we isolate this modal mechanism and exploit it in two models.

For a single hyperbolic or parabolic equation the passage from a resolvent estimate to a
decay rate is by now routine \cite{ArendtBatty,BattyChillTomilov,BorichevTomilov,Rozendaal}.
Coupled systems are different. The generator is not a differential operator on one spatial
domain but the combination of two evolutions linked through a lower-dimensional interface,
and its resolvent is obtained by eliminating one component through a transfer function.
That elimination produces a scalar or matrix denominator whose smallness, rather than the
smoothing of either component alone, controls the growth of $(\ii s-A)^{-1}$. For
one-dimensional wave--heat couplings the sharp rates have been obtained by direct spectral
analysis \cite{BattyPaunonenSeifert1D,Duyckaerts,ZhangZuazua2004,ZhangZuazua2007}; for
networks the dependence on the length vector makes a universal envelope uninformative
\cite{LiWang2024,NPS}. The present paper addresses this denominator directly.

\subsection{The abstract boundary-coupled model}

The abstract framework for systems joined along a common boundary is due to
Nicaise--Paunonen--Seifert \cite{NPS}. Let $X_1,X_2$ and $U_1,U_2$ be Hilbert spaces, let
$L_j:D(L_j)\subset X_j\to X_j$ be densely defined operators and let
$G_j,K_j:D(L_j)\to U_j$ be boundary trace operators, $j=1,2$. A triple $(G,L,K)$ is an
\emph{internally well-posed boundary node} on $(U,X,U)$ if
$G,K\in\mathcal B(D(L),U)$ for the graph norm, $L|_{\Ker G}$ generates a $C_0$-semigroup
on $X$, and $G$ has a bounded right inverse; it is \emph{impedance passive} if
\begin{equation}\label{eq:passive}
\Rea\inner{Lx}{x}_X\le\Rea\inner{Gx}{Kx}_U,\qquad x\in D(L).
\end{equation}
Here $Gx$ is the boundary value imparted to the node and $Kx$ the conjugate force;
\eqref{eq:passive} is the abstract integration-by-parts identity expressing that the
internal energy can grow at most at the rate at which power is supplied through the port.
It is the classical passivity condition of infinite-dimensional systems theory
\cite{Salamon,Staffans,MalinenStaffans}, and by Lumer--Phillips it makes the semigroup
generated by $L|_{\Ker G}$ contractive \cite[Thm.~II.3.15]{EngelNagel}. Given a bounded
\emph{interconnection operator} $J\in\mathcal B(U_1,U_2)$, the coupled system is
\begin{equation}\label{eq:coupled}
\begin{cases}
\dot z_1(t)=L_1z_1(t),\quad \dot z_2(t)=L_2z_2(t),\\
G_1z_1(t)=J^*K_2z_2(t),\qquad G_2z_2(t)=-JK_1z_1(t).
\end{cases}
\end{equation}
This is the general coupling studied in \cite[(3.1)]{NPS}; the special case
$U_1=U_2=U$, $J=I$ is their basic model \cite[(1.1)]{NPS}. The operator $J$ is not required
to be unitary: it describes the orientation (and, for scalar ports, a possible phase)
between the two port spaces. In the applications below $U_1=U_2=\C$ and $J=1$; the general
form is recorded because it is the natural setting of the transfer-function reduction.
The coupled generator is $A=\diag(L_1,L_2)$ with domain
\begin{equation}\label{eq:DA-abstract}
D(A)=\big\{(z_1,z_2)\in D(L_1)\times D(L_2):\
G_1z_1=J^*K_2z_2,\ G_2z_2=-JK_1z_1\big\}.
\end{equation}
The signs in \eqref{eq:coupled} are chosen so that the two port contributions to the
energy balance cancel: if both nodes satisfy \eqref{eq:passive}, then
$\Rea\inner{Az}{z}\le0$; under the additional spectral condition of
\cite[Prop.~3.5]{NPS} the operator $A$ generates a contraction semigroup on
$X=X_1\times X_2$. See also \cite{AaltoMalinen,Staffans} for the composition of
passive boundary control systems.
For $\lambda$ in the resolvent set of $A_2=L_2|_{\Ker G_2}$, the \emph{transfer function}
of the second node is the analytic operator family $P_2(\lambda)\in\mathcal B(U_2)$
defined by $P_2(\lambda)u=K_2x$, where $x\in D(L_2)$ solves
$(\lambda-L_2)x=0$, $G_2x=u$ \cite[Prop.~2.4]{NPS}. Lemma~3.4 of \cite{NPS} then reduces
spectral analysis of $A$ to invertibility of the shifted node
$S_\lambda=\lambda-L_1$ on $\Ker(G_1+J^*P_2(\lambda)JK_1)$, and the resolvent of $A$
is expressed through $S_\lambda^{-1}$ and the bounded factors $H_\lambda$ and
$(\lambda-A_2)^{-1}$. Under the hypotheses of \cite[Thm.~3.1]{NPS} this yields the bound
\begin{equation}\label{eq:NPS-bound}
\|(\ii s-A)^{-1}\|\lesssim
M_0(s)+N_0(s)^2M_2(s)^2\frac{\mu(s)}{\eta(s)},\qquad s\in E,
\end{equation}
where $M_j$ bounds $(\ii s-A_j)^{-1}$, $N_0$ bounds the incoming trace $K_2(\ii s-A_2)^{-1}$,
$\mu(s)=1+\|P_2(1+\ii s)\|^2$ and $\eta(s)$ is a lower bound for $\Rea P_2(\ii s)$.

The bound \eqref{eq:NPS-bound} is uniform over impedance-passive couplings:
$M_0(s)=\sup_{|r|\le s}\|(\ii r-A_0)^{-1}\|$ is a global envelope, and $\eta(s)^{-1}$ is
the worst dissipation over the port space. It is not a statement about a particular
frequency. When growth is carried by resonance peaks, the envelope records only
the largest peak and discards its width and density. To make this concrete, suppose
$\|(\ii r-A_0)^{-1}\|$ has peaks of height $h_n$ at an increasing sequence $r_n\to\infty$
and is bounded elsewhere. Then $M_0(s)=\max_{r_n\le s}h_n$ is a step function that remembers
the largest height but neither the number of peaks below $s$ nor their widths. The decay
rate, however, depends on how the heights $h_n$ balance against the spacing $r_{n+1}-r_n$;
two systems with the same envelope can have different rates. In the Timoshenko example
below the peaks are indeed sparse; in the network example the corresponding peaks occur
at every undamped eigenvalue and are not sparse (Section~\ref{sec:peak}). This loss is
distinct from the optimality of the semigroup--resolvent translation, which is not at
issue here.

\subsection{Scope of the two models and the modal mechanism}

The two models have different coupling types and different histories. The star-shaped
wave--heat network of Section~\ref{sec:network} is a genuine
instance of \eqref{eq:coupled}: its wave and heat subsystems are impedance-passive boundary
nodes on $(\C,X_j,\C)$ joined by $G_1z_1=K_2z_2$, $G_2z_2=-K_1z_1$ with $J=1$; the
characterisation \eqref{eq:DA-abstract} is worked out in \eqref{eq:DA-net}. Hence
\eqref{eq:NPS-bound} and \cite[Thm.~4.1(c)]{NPS} apply to it, and our results sharpen the
\emph{input} of the latter. The thermoviscoelastic Timoshenko system of
Section~\ref{sec:timo} is instead coupled \emph{in the interior}, through the strain
$\phi_x+\psi$ and its time derivative; it has no boundary-node pair in the sense of
\cite[\S~2]{NPS}, and we make no claim that \eqref{eq:NPS-bound} applies to it. The known
$t^{-1/16}$ rate for that system arose from an interpolation chain in the resolvent
estimate \cite{JDE}, not from a deficiency of the duality theorem.

Stabilisation of networks of elastic strings goes back to \cite{AmmariJellouli}, with
Valein--Zuazua \cite{VZ} treating the wave equation on one-dimensional networks; planar
heat--wave networks were analysed by Han--Zuazua \cite{HanZuazua}, and the general theory of
propagation and control on one-dimensional multi-structures is set out in
\cite{DagerZuazua}. Sharp polynomial rates for a single one-dimensional wave--heat coupling
and for interface couplings were obtained in \cite{BattyPaunonenSeifert1D,Duyckaerts} and
\cite{ZhangZuazua2004,ZhangZuazua2007}; Li--Wang \cite{LiWang2024} treated several network
configurations. The Timoshenko model has a parallel history: the shear correction dates to
\cite{Timoshenko1921}, and the damping generated by a fading memory was analysed in the
viscoelasticity theory of \cite{Dafermos,Pata2009,ChepyzhovPata}. Our aim is not to improve
these rates by a different energy method, but to isolate the part of the abstract resolvent
input that is responsible for the loss in each case.

What the models share is the \emph{modal peak mechanism} of Section~\ref{sec:abstract}.
In each, a $6\times6$ Fourier block (Timoshenko) or a scalar harmonic reduction (network)
has a determinant that splits into a vanishing resonant part and a non-resonant part which,
when non-zero, caps the peak. The resonance location is arithmetic---a Diophantine
distance $d_n$ or $\delta_n$---while the cap is algebraic, determined by the transfer
function or by a phase identity. The parallel is at this level, not at that of the
coupling topology.

Section~\ref{sec:abstract} states the mechanism in abstract form.
Sections~\ref{sec:timo} and~\ref{sec:network} contain the two models in a parallel format:
the full PDE, its parameters, its position relative to the abstract framework, and a
comparison with known rates. Sections~\ref{sec:ae} and~\ref{sec:peak} supply the
arithmetic and algebraic inputs for the network; Section~\ref{sec:synth} combines them
with the abstract theorem for both models, and Section~\ref{sec:num} reports numerical
tests.

The method does not improve \eqref{eq:NPS-bound}, which is a worst-case bound over a
class of couplings and admits sharp examples, and it does not change the semigroup--resolvent
duality, which is optimal. It improves the resolvent bound for specific systems. For the
internally coupled thermoviscoelastic Timoshenko system the rate $o(t^{-1/16})$ came from
the interpolation chain $1\to\tfrac12\to\tfrac14\to\tfrac18$ in \cite[Prop.~6.5]{JDE}; the
factor $16$ reflects that proof strategy, not the spectrum. Section~\ref{sec:timo} replaces
the chain by a direct spectral computation, giving the peak law $(d_n+n^{-2})^{-1}$ and,
generically, essentially $t^{-1}$ decay; the duality of \cite{NPS} is used unchanged.

For the wave--heat networks of \cite[Thm.~4.5 and Cor.~4.6]{NPS} the final exponent has two
ingredients: a Diophantine hypothesis on the edge-length ratios (constant type, a set of
measure zero) and a transfer estimate degrading $t^{-1/(N-1)}$ for the boundary-damped
wave network to $t^{-4/(4N-3)}$ for the coupled system. We treat them separately.

\subsection*{Main results and contributions}

The main results are functional-analytic in character. Theorem~\ref{lem:peak} is a
weighted resolvent theorem for operator pencils on an arbitrary port space: after
elimination of one component the resolvent factors through an operator pencil $S(s)$, and
an operator-valued coercivity condition at a resonance determines the peak height, with
a non-resonant part acting as a cap that may be absent. The weight $W$ is unbounded and
need not commute with the generator. The finite-dimensional determinant criterion is a
corollary, and an infinite-port example with non-normal coupling is included.
Theorem~\ref{thm:ae} replaces the zero-measure
constant-type hypothesis of \cite[Cor.~4.6]{NPS} by a full-measure condition, at the cost of
an arbitrarily small loss of exponent, by combining a Weyl separation estimate with a
coarea argument and Borel--Cantelli. Theorem~\ref{thm:netpeak} computes the resolvent of the
reduced wave--heat node explicitly and identifies the cap as the algebraic decay of the
heat transfer function \cite{BattyPaunonenSeifert1D,Duyckaerts,ZhangZuazua2004} rather than
an additional non-degeneracy identity. These are resolvent estimates for contraction
semigroups generated by mixed hyperbolic--parabolic couplings, and the passage to decay
rates uses the duality of \cite{NPS} unchanged. The Timoshenko rate is stated with its
kernel hypothesis in Theorem~\ref{thm:timo-rate}. They are stated in detail below.

\begin{enumerate}[label=(\roman*)]
\item A weighted resolvent theorem for unbounded operator pencils
      (Section~\ref{sec:abstract}). The resolvent is factored through an operator pencil
      $S(s)$ on a port space $U$ that may be infinite dimensional, and the weight $W$
      need not commute with the generator. If $S(s_n)$ is coercive except in one
      direction, the peak height is the reciprocal of the coercivity constant, with a
      non-resonant part supplying a cap when present. No determinant or diagonalisation
      is required; the finite-dimensional determinant criterion is recovered as a
      corollary (Corollary~\ref{cor:fd}), and an infinite-port example with non-normal
      coupling is worked out (Section~\ref{subsec:infport}, Corollary~\ref{cor:infport});
      there a small off-diagonal perturbation is verified by an explicit
      coercivity lemma. Part~(b) interpolates the peak exponent with a coarse
      baseline along $D(W^\rho)$; in the two models the baseline is in fact sharp,
      so this interpolation degenerates and is included for other settings.

\item Verification on the internally coupled Timoshenko system
      (Section~\ref{sec:timo}). The non-resonant component is
      $P^*(\lambda_n)\to c^*n^4$ with $c^*=-\sigma^2\rho_1c_\psi^6/\chi\ne0$, so the cap
      exponent is $n^{-2}$ and the peak law becomes $(d_n+n^{-2})^{-1}$. The rate is
      proved for the step kernel \eqref{eq:kernel} in the normalised regime
      \eqref{eq:timo-reg} (small kernel mass $\ell$ and small $q$); the restrictions
      enter only the localisation argument and do not change the exponent
      (Theorem~\ref{thm:timo-rate}). The Fourier matrix, its determinant split and
      the Diophantine input are all computed in Section~\ref{sec:timo}.

\item Verification on the boundary-coupled wave--heat network
      (Section~\ref{sec:network}), including the complete boundary-node description
      $(G_j,L_j,K_j)$, $J=1$, and the energy spaces in which \eqref{eq:coupled} is realised.

\item An almost-everywhere version of the constant-type hypothesis for star-shaped
      wave--heat networks (Section~\ref{sec:ae}). On a full-measure set of length vectors,
      the rate of \cite[Cor.~4.6]{NPS} holds up to an arbitrary $\varepsilon$-loss. This
      replaces a zero-measure arithmetic condition by a generic one, at a quantified cost.

\item A precise harmonic reduction and a pointwise peak law for the network
      (Section~\ref{sec:peak}): the reduced characteristic equation
      \eqref{eq:char}, the two-sided estimate \eqref{eq:netpeak}, the uniform lower
      bound $\norm{S_{\ii\omega_n}^{-1}}\gtrsim\omega_n^{1/2}$ at the undamped
      eigenvalues together with the matching local two-sided estimate,
      and the capped law
      $\min\{\delta^{-1},\omega^{1/2}\}$ in the near-double-pole window
      \eqref{eq:window2}. The cap is active only on that window and does not by
      itself improve the global rate.
\item A synthesis (Section~\ref{sec:synth}) explaining that, for the network, the
      Diophantine and peak inputs act at different frequency sets, so the rigorous
      global rate remains the transfer estimate of Theorem~\ref{thm:ae}; and three
      qualitative numerical illustrations (Section~\ref{sec:num}) of the Diophantine
      input, the reduced resolvent at an exceptional mode, and the full coupled PDE
      in the time domain.
\end{enumerate}

The division of labour in Theorem~\ref{lem:peak} is what makes the two examples tractable.
The exponent $\beta$ is arithmetic: it is a Diophantine quantity determined by the
lengths of the network or the wave speed of the beam, and Dirichlet's theorem gives a
lower bound for it that is generically sharp by Borel--Cantelli. The cap $\kappa$ and the
adjugate scale $\nu$ are algebraic: they are read off from the characteristic matrix and
its transfer function, and are independent of the arithmetic data. The resonance height is
governed by the smaller of the two, so improving the decay rate splits into two independent
problems---sharpen the Diophantine information, or identify the cap---and the theorem
converts an improvement in either into a decay rate without redoing the spectral analysis.
In the Timoshenko system the cap is already complete and only the arithmetic input is
generic. In the network the two inputs act at different frequency sets: the Diophantine
estimate controls the undamped eigenvalues, whereas the peak law describes the
near-double-pole window; the peak law alone does not produce a rate.

The placement of the dissipative port is essential to item~(v): edge~0 couples to the
heat equation at $x=\len_0$, not at the Kirchhoff centre. With this placement the scalar
mismatch $\Phi$ of Section~\ref{sec:peak} separates the Kirchhoff and heat contributions
exactly; placing the port at the Kirchhoff centre would instead couple the heat equation
to the sum over all edges and destroy this separation.

\section{Weighted resolvent peaks for unbounded operator pencils}\label{sec:abstract}

Let $A$ generate a contraction semigroup on a Hilbert space $X$ with
$\ii\R\subset\rho(A)$, the spectral condition in the Hilbert-space resolvent criterion
\cite[Thm.~4.1]{NPS}; see also \cite[Chap.~V]{EngelNagel} and
\cite{Rozendaal,BattyChillTomilov}. Let $W\ge1$ be a positive self-adjoint operator on
$X$, possibly unbounded, with $W^{-1}$ compact, and write
\[
X_\rho=D(W^\rho),\qquad \norm{u}_\rho=\norm{W^\rho u}_X,\qquad 0\le\rho\le1,
\]
so that $[X_0,X_1]_\rho=X_\rho$ isometrically. No commutation relation between $A$ and
$W$ is assumed.

The results are formulated for the operator pencil that appears after elimination of
one component of a coupled system. Let $U$ be a second Hilbert space---the port space,
which may be infinite-dimensional---and suppose that for every $s\in\R$ the resolvent
admits a Schur-complement factorisation
\begin{equation}\label{eq:schur}
(\ii s-A)^{-1}=R_0(s)+F(s)\,S(s)^{-1}\,E(s),
\end{equation}
with $R_0(s)\in\mathcal B(X)$, $E(s)\in\mathcal B(X,U)$,
$F(s)\in\mathcal B(U,X)$ and an invertible $S(s)\in\mathcal B(U)$. Thus $s\mapsto S(s)$
is an operator pencil on $U$: it may depend on $s$ in an arbitrary bounded way and need
not be diagonalisable. Resonance peaks are carried by $S(s)^{-1}$; the weight $W$
enters through the regularity of $F$ and $E$, and not through a block diagonalisation
of $A$.

\begin{assumption}[Baseline]\label{ass:base}
There are $C>0$ and $\gamma_0\ge0$ such that, for all $s\in\R$,
\[
\norm{R_0(s)}+\norm{F(s)}\norm{E(s)}\norm{S(s)^{-1}}
+\norm{WR_0(s)W^{-1}}\le C(1+\abs s)^{\gamma_0}.
\]
\end{assumption}

\begin{assumption}[Transfer weights]\label{ass:weight}
There are $C$ and $q_0$ such that the transfer product
$q(s):=\norm{WF(s)}\norm{E(s)W^{-1}}$ satisfies
$q(s)\le C(1+\abs s)^{q_0}$ for all $s\in\R$ and
$q(s)\asymp q(s_n)$ whenever $\abs{s-s_n}\le1$. The resonances are ordered so that
$s_n\asymp n$ and $\inf_n(s_{n+1}-s_n)>0$; in particular each unit window
contains at most finitely many $s_n$.
\end{assumption}

The peak condition is an operator-valued coercivity statement. It replaces the
finite-dimensional determinant split and is meaningful also when $U$ is infinite
dimensional.

\begin{assumption}[Operator-valued resonance]\label{ass:coerce}
There exist numbers $s_n\to\infty$, $a_n,\delta_n>0$ and $\kappa_n\in(0,\infty]$,
with $\kappa_n=\infty$ indicating the absence of a cap, constants $c_0,C_1>0$
and unit vectors $u_n\in U$ such that
\begin{equation}\label{eq:coerce}
\norm{S(s_n)u}\ge c_0\,a_n(\delta_n+\kappa_n)\norm u\quad (u\in U),\qquad
\norm{S(s_n)u_n}\le C_1\,a_n(\delta_n+\kappa_n),
\end{equation}
where $a_n(\delta_n+\kappa_n)$ is read as $a_n\delta_n$ when $\kappa_n=\infty$.
\end{assumption}

The first inequality in \eqref{eq:coerce} gives an upper bound on $\norm{S(s_n)^{-1}}$
and the second a matching lower bound; these two estimates are the only part of
Assumption~\ref{ass:coerce} used in the proof of Theorem~\ref{lem:peak}(a). A
practical way to verify them is to split
$S(s_n)=S_n^{\mathrm{res}}+S_n^{\mathrm{nr}}+E_n$ with
$\norm{S_n^{\mathrm{res}}}\le C a_n\delta_n$,
$\norm{S_n^{\mathrm{nr}}u}\ge c\,a_n\kappa_n\norm u$ and
$\norm{E_n}=o(a_n(\delta_n+\kappa_n))$. If $S_n^{\mathrm{nr}}$ is invertible with
$\norm{S_n^{\mathrm{nr}}u}\ge c a_n\kappa_n\norm u$ and
$\norm{S_n^{\mathrm{res}}}\,\norm{(S_n^{\mathrm{nr}})^{-1}}<1-c$, then
$\norm{S(s_n)u}\ge(c-\norm{S_n^{\mathrm{res}}}\norm{(S_n^{\mathrm{nr}})^{-1}})
a_n\kappa_n\norm u$ for $c\le1$, and \eqref{eq:coerce} follows because
$a_n\kappa_n\asymp a_n(\delta_n+\kappa_n)$ in this regime; this is the operator
analogue of the phase-separation condition used for finite matrices. When
$\delta_n\gg\kappa_n$ the lower bound in \eqref{eq:coerce} is instead a genuine
no-cancellation condition between the resonant and non-resonant parts, and
cannot be deduced from the norms alone; Lemma~\ref{lem:perturb} below checks
both inequalities directly in a situation where no such splitting exists.

\begin{assumption}[Off-resonance control]\label{ass:offgen}
For $\abs{s-s_n}\le1$,
\begin{equation}\label{eq:near}
\norm{S(s)^{-1}}\le C\,a_n^{-1}\big(\delta_n+\kappa_n+\abs{s-s_n}\big)^{-1},
\end{equation}
and for $\abs{s-s_n}\ge1$ for every $n$,
$\norm{S(s)^{-1}}\le C\,q(s)^{-1}(1+\abs s)^{\gamma_0}$.
\end{assumption}

The decay conclusion below is obtained by applying the resolvent criterion of
\cite[Thm.~4.1(c)]{NPS} to the semigroup on the scale $X_\rho$. That restriction is
not automatic when $A$ and $W$ do not commute; we therefore isolate it as a separate
hypothesis. For the Timoshenko block it follows from contractivity in the energy norm
and interpolation; the network model uses only part~(a) and the unweighted transfer
estimate, so this hypothesis is not needed there.

\begin{assumption}[Restricted semigroup]\label{ass:restricted}
For $\rho\in[0,1]$ write $T_\rho(t)=W^\rho T(t)W^{-\rho}$. We require that
$T_\rho$ be a $C_0$-semigroup on $X$, with generator $W^\rho AW^{-\rho}$
(domain $W^\rho D(A)$); when $W^\rho D(A)=D(A)\cap X_\rho$ this is the part of
$A$ in $D(A)\cap X_\rho$. Equivalently
$\sup_{0\le t\le1}\norm{T_\rho(t)}<\infty$ and $T_\rho$ is strongly continuous
at $t=0$.
\end{assumption}

\begin{theorem}[Unbounded-weight peak and interpolated resolvent bound]\label{lem:peak}
We separate the peak identity, which uses only the coercivity assumption, from the
weighted bound, which uses the full set of assumptions.
\begin{enumerate}[label=(\alph*)]
\item Under Assumption~\ref{ass:coerce} the peak identity, with constants independent of
$n$, reads
\begin{equation}\label{eq:abstract-peak}
\norm{S(s_n)^{-1}}\asymp\frac{1}{a_n(\delta_n+\kappa_n)} .
\end{equation}
Thus $\delta_n\ll\kappa_n$ gives a peak of height
$\asymp(a_n\kappa_n)^{-1}$ capped by the non-resonant component, while
$\kappa_n=\infty$ gives an uncapped peak $\asymp(a_n\delta_n)^{-1}$.

\item Assume~\ref{ass:base},~\ref{ass:weight},~\ref{ass:coerce},~\ref{ass:offgen}
and~\ref{ass:restricted}.
Here and below $X\gtrsim_\varepsilon Y$ means $X\ge c_\varepsilon Y$ with
$c_\varepsilon>0$ depending only on $\varepsilon$ and the fixed parameters of the model.
Suppose that, for every $\varepsilon>0$,
$\delta_n\gtrsim_\varepsilon n^{-\beta-\varepsilon}$ and $\kappa_n\gtrsim n^{-\kappa}$
eventually, and that $q(s_n)/a_n\asymp n^\nu$. Set
$\gamma=\min\{\beta,\kappa\}+\nu$ and
\begin{equation}\label{eq:gammabar}
\bar\gamma=\max\{\gamma,\gamma_0\}.
\end{equation}
Then for every $\eta>0$ and $\rho\in[0,1]$,
\begin{equation}\label{eq:weighted-res}
\norm{W^\rho(\ii s-A)^{-1}W^{-\rho}}
\le C_\eta(1+\abs s)^{\alpha_\rho+\eta},\qquad
\alpha_\rho=(1-\rho)\gamma_0+\rho\,\bar\gamma .
\end{equation}
Consequently, if $z_0\in D(A)\cap X_\rho$ then
$\norm{T(t)z_0}_\rho=o(t^{-1/(\alpha_\rho+\eta)})$.
Here $\alpha_\rho$ interpolates linearly between $\gamma_0$ at $\rho=0$ and
$\bar\gamma=\max\{\gamma,\gamma_0\}$ at $\rho=1$; with this safe convention the
full-weight bound is never better than the coarse baseline. If $\gamma\ge\gamma_0$
then $\bar\gamma=\gamma$ and $\alpha_\rho$ increases from $\gamma_0$ to $\gamma$;
if $\gamma\le\gamma_0$ then $\bar\gamma=\gamma_0$ and $\alpha_\rho\equiv\gamma_0$.
In the Timoshenko application the coarse exponent inherited from the literature is
superseded by a sharp global envelope at exponent $\gamma$ (Section~\ref{sec:timo}),
so one may take $\gamma_0=\gamma$ in Assumption~\ref{ass:base} and
$\alpha_\rho=\gamma$ for every $\rho$. The network uses only part~(a) and does not
invoke this baseline; the interpolation in (b) is recorded for settings where only
a coarse envelope is available.
\end{enumerate}
\end{theorem}
\begin{proof}
(a) Let $S_n=S(s_n)$ and $b_n=a_n(\delta_n+\kappa_n)$. Applying the first inequality
of \eqref{eq:coerce} to $u=S_n^{-1}v$ gives $\norm v\ge c_0b_n\norm{S_n^{-1}v}$ for
every $v$, hence $\norm{S_n^{-1}}\le(c_0b_n)^{-1}$. For the reverse inequality use
$\norm{u_n}=1$ and the second inequality of \eqref{eq:coerce}:
\[
1=\norm{u_n}=\norm{S_n^{-1}S_nu_n}\le\norm{S_n^{-1}}\norm{S_nu_n}
\le C_1b_n\norm{S_n^{-1}},
\]
so $\norm{S_n^{-1}}\ge(C_1b_n)^{-1}$. The two cases $\delta_n\ll\kappa_n$ and
$\kappa_n=\infty$ are read off from $b_n\asymp a_n\kappa_n$ and $b_n=a_n\delta_n$.

(b) Write $T_s=(\ii s-A)^{-1}$. We first prove the full-weight endpoint
\begin{equation}\label{eq:strong-bound}
\norm{WT_sW^{-1}}\le C_\eta(1+\abs s)^{\bar\gamma+\eta}.
\end{equation}
By \eqref{eq:schur} and Assumption~\ref{ass:base},
\[
\norm{WT_sW^{-1}}\le C(1+\abs s)^{\gamma_0}+q(s)\norm{S(s)^{-1}}.
\]
If $\abs{s-s_n}\ge1$ for every $n$, Assumption~\ref{ass:offgen} gives
$q(s)\norm{S(s)^{-1}}\le C(1+\abs s)^{\gamma_0}$, which is bounded by the right-hand
side of \eqref{eq:strong-bound} since $\gamma_0\le\bar\gamma$. If $\abs{s-s_n}\le1$ for
some $n$, then $s\asymp s_n\asymp n$ and $q(s)\asymp q(s_n)$ by
Assumption~\ref{ass:weight}; with \eqref{eq:near} and $q(s_n)/a_n\asymp n^\nu$,
\[
q(s)\norm{S(s)^{-1}}
\lesssim n^\nu\big(n^{\beta+\eta}\wedge n^\kappa\big)
=n^{\gamma+\eta}\lesssim(1+\abs s)^{\bar\gamma+\eta}.
\]
By Assumption~\ref{ass:weight} the $s_n$ are uniformly separated, so only $O(1)$
of them lie in the unit window around $s$ and \eqref{eq:strong-bound} follows. To interpolate, note that for fixed $s$ the map
$z\mapsto W^zT_sW^{-z}$ is analytic on $0\le\Re z\le1$ with values in
$\mathcal B(X)$: it is bounded at $\Re z=0$ by Assumption~\ref{ass:base} and at
$\Re z=1$ by \eqref{eq:strong-bound}, and the family is the complex interpolation
family of the scale $[X_0,X_1]_\rho=X_\rho$. On $\Re z=0$ its norm is at most
$C(1+\abs s)^{\gamma_0}$; on $\Re z=1$ it is at most $C_\eta(1+\abs s)^{\bar\gamma+\eta}$.
Hadamard's three-lines lemma at $\Re z=\rho$ gives
\[
\norm{W^\rho T_sW^{-\rho}}_{X\to X}
\le C_\eta(1+\abs s)^{(1-\rho)\gamma_0+\rho(\bar\gamma+\eta)},
\]
which is \eqref{eq:weighted-res} after absorbing $\rho\eta\le\eta$ into $C_\eta$.
Finally, for $z_0\in D(A)\cap X_\rho$, Assumption~\ref{ass:restricted} makes the
orbit lie in $X_\rho$ and identifies the generator of the restricted semigroup with
$W^\rho AW^{-\rho}$. Applying \cite[Thm.~4.1(c)]{NPS} to that semigroup, whose
imaginary-axis resolvent satisfies \eqref{eq:weighted-res}, gives
$\norm{T(t)z_0}_\rho=o(t^{-1/(\alpha_\rho+\eta)})$.
\end{proof}

\subsection{Finite-dimensional reductions}\label{subsec:fd}

In the two models below the port space is finite dimensional and the pencil is
generated by Fourier blocks. We record here the hypotheses in that language and show
that they imply Assumption~\ref{ass:coerce}; this makes the older determinant-based
statement a corollary of Theorem~\ref{lem:peak}. Let $(P_n)$ be finite-rank
projections on $X$ with $Y_n=\operatorname{Ran}P_n$, $W_n=W|_{Y_n}$ and
$w_n:=\norm{W_n}\asymp n$. Suppose that on $Y_n$
\[
P_n(\ii s-A)^{-1}P_n=W_nM_n(\ii s)^{-1}W_n^{-1},
\]
with $M_n(\lambda)$ an invertible $m_n\times m_n$ matrix holomorphic near
$\lambda_n=\ii s_n$, and set $A_n=\norm{W_n\adj M_n(\lambda_n)W_n^{-1}}$.

\begin{assumption}[Split determinant]\label{ass:split}
There are scalar functions $\Delta_n^{\mathrm{res}}$, $\Delta_n^{\mathrm{nr}}$ and
$a_n>0$ with
\[
\det M_n(\lambda)=\Delta_n^{\mathrm{res}}(\lambda)+\Delta_n^{\mathrm{nr}}(\lambda)+E_n(\lambda),
\]
$\abs{\Delta_n^{\mathrm{res}}(\lambda_n)}\asymp a_n\delta_n$,
$\abs{\Delta_n^{\mathrm{res}}(\lambda_n+t)}\asymp a_n(\delta_n+\abs t)$ for $\abs t\le1$,
$\abs{\Delta_n^{\mathrm{nr}}(\lambda_n)}\asymp a_n\kappa_n$ with
$\kappa_n\in(0,\infty]$, and $\abs{E_n(\lambda_n)}=o(a_n(\delta_n+\kappa_n))$.
Here $\delta_n\ge0$ measures the distance to the resonance.
\end{assumption}

\begin{assumption}[No cancellation]\label{ass:nocancel}
There is $c_0>0$ such that
$\abs{\det M_n(\lambda_n)}\ge c_0a_n(\delta_n+\kappa_n)$. This holds, in particular,
when the leading contributions have different phases, e.g.\
$\Delta_n^{\mathrm{res}}(\lambda_n)=\ii c_1a_n\delta_n(1+o(1))$ with $c_1\ne0$ and
$\Delta_n^{\mathrm{nr}}(\lambda_n)=c_2a_n\kappa_n(1+o(1))$ with $c_2\ne0$ real.
\end{assumption}

\begin{assumption}[Adjugate scale and test vector]\label{ass:adj}
$\norm{W_n\adj M_n(\lambda_n)W_n^{-1}}\asymp A_n$, and there is a unit vector $g_n$
with $\norm{W_n^{-*}g_n}\lesssim1$ such that
$\abs{\inner{W_n\adj M_n(\lambda_n)W_n^{-1}g_n}{g_n}}\gtrsim A_n$.
\end{assumption}

\begin{assumption}[Off-resonance control]\label{ass:off}
For $\abs{\lambda-\lambda_n}\le1$,
\begin{equation}\label{eq:near-fd}
\abs{\det M_n(\ii\lambda)}\gtrsim a_n\big(\delta_n+\kappa_n+\abs{\lambda-s_n}\big),
\end{equation}
and for $\abs{\lambda-s_n}\ge1$ either $\abs{\det M_n(\ii\lambda)}\gtrsim A_n$ or an
equivalent lower bound after subtracting the finitely many other eigenvalues of the
same block.
\end{assumption}

\begin{corollary}[Finite-dimensional block version]\label{cor:fd}
Under Assumptions~\ref{ass:split}--\ref{ass:adj} and \ref{ass:off}, for every $n$,
\begin{equation}\label{eq:abstract-peak-fd}
\norm{P_n(\ii s_n-A)^{-1}P_n}\asymp\frac{A_n}{a_n(\delta_n+\kappa_n)} .
\end{equation}
If in addition $A_n/a_n\asymp n^\nu$ and Assumptions~\ref{ass:base},
\ref{ass:weight} and~\ref{ass:restricted} hold with
$\gamma_0\le\min\{\beta,\kappa\}+\nu$, then Theorem~\ref{lem:peak}(b) applies with
$q(s_n)/a_n$ replaced by $A_n/a_n$ and yields the weighted bound
\eqref{eq:weighted-res} with $\gamma=\min\{\beta,\kappa\}+\nu$.
\end{corollary}
\begin{proof}
We argue block by block, with the single-block pencil
$S_n(s)=W_nM_n(\ii s)W_n^{-1}$ on the finite-dimensional space $U=Y_n^*$; no
infinite direct sum is needed. Then
$S_n(\lambda_n)^{-1}=W_nM_n(\lambda_n)^{-1}W_n^{-1}$ and
$\adj S_n=W_n\adj M_nW_n^{-1}$. Assumptions~\ref{ass:split} and~\ref{ass:nocancel}
give the two-sided estimate
\begin{equation}\label{eq:det-size}
\abs{\det S_n(\lambda_n)}\asymp a_n(\delta_n+\kappa_n).
\end{equation}
For $u\in Y_n^*$, the identity $u=S_n^{-1}S_nu=(\adj S_n/\det S_n)S_nu$ and
Assumption~\ref{ass:adj} give
\[
\norm{S_n(\lambda_n)u}\ge\frac{\abs{\det S_n(\lambda_n)}}{\norm{\adj S_n}}\norm u
\gtrsim\frac{a_n(\delta_n+\kappa_n)}{A_n}\norm u .
\]
For the matching upper bound put $v_n=\adj S_n(\lambda_n)g_n$ with $g_n$ as in
Assumption~\ref{ass:adj}. Then $\norm{v_n}\gtrsim A_n$ while
$S_n(\lambda_n)v_n=\det S_n(\lambda_n)g_n$, so
$\norm{S_n(\lambda_n)v_n}\lesssim a_n(\delta_n+\kappa_n)$. After normalising $v_n$,
Assumption~\ref{ass:coerce} holds with $a_n/A_n$ in place of $a_n$.
Theorem~\ref{lem:peak}(a) then yields
\eqref{eq:abstract-peak-fd}. The additional hypotheses of
Theorem~\ref{lem:peak}(b) are those stated in the corollary: \eqref{eq:near-fd}
gives Assumptions~\ref{ass:offgen}, and $q(s_n)=\norm{F(s_n)}\norm{E(s_n)}\asymp
A_n/a_n$ for the single block. The vector $g_n$ in Assumption~\ref{ass:adj} exists
automatically: the numerical radius of an operator on a finite-dimensional Hilbert
space is at least half its norm, and $W_n\ge1$ makes $W_n^{-*}$ contractive, so a
unit vector with $\abs{\inner{W_n\adj M_nW_n^{-1}g_n}{g_n}}\gtrsim
\norm{W_n\adj M_nW_n^{-1}}$ and $\norm{W_n^{-*}g_n}\le1$ exists.
\end{proof}

\subsection{An infinite-port example}\label{subsec:infport}

The theorem applies to configurations that cannot be reduced to finite matrices.
The prototype below has an infinite-dimensional port space, a non-normal coupling
operator and a weight that does not commute with $A$. We carry out the
perturbation argument in full, because the coupling is small only relative to
the \emph{separation of the poles}, not relative to the height of the peak; the
latter assertion would be false.

Let $U=\ell^2(\N)$ with basis $(e_k)$ and let $B$ be the right shift,
$Be_k=e_{k+1}$. For $0<\theta<1$ put $J=I+\theta B$. Then $J$ is invertible,
$\norm{J^{-1}}\le(1-\theta)^{-1}$ and $\Re J\ge(1-\theta)I$, while $J$ is
non-normal. For every $k$ let $(G_{1,k},L_{1,k},K_{1,k})$ and
$(G_{2,k},L_{2,k},K_{2,k})$ be impedance-passive boundary nodes formed by a wave
edge of length $\len_k$ and a heat edge, as in Section~\ref{sec:network}. The
lengths are pairwise distinct and lie in a compact subset of $(0,\infty)$, so
that the scalar estimates of Theorem~\ref{thm:netpeak} are uniform in $k$. Direct
sums give nodes $(G_j,L_j,K_j)$ on the $\ell^2$-ports, and the coupling
\begin{equation}\label{eq:infport}
G_1z_1=J^*K_2z_2,\qquad G_2z_2=-JK_1z_1
\end{equation}
defines a contraction generator by \cite[Thm.~3.1]{NPS}. Put
$W=\bigoplus_k w_kI$ with $w_k\uparrow\infty$ and
$\sup_k w_{k+1}/w_k<\infty$; then $WJW^{-1}=I+\theta WBW^{-1}$ is bounded, while
$W$ does not reduce $A$ because $J$ mixes the ports.

Eliminating the heat component gives the operator pencil
\begin{equation}\label{eq:inf-pencil}
S(s)=D_1(s)+J^*D_2(s)J,\qquad D_j(s)=\operatorname{diag}(d_{j,k}(s)),
\end{equation}
where $d_{1,k}+d_{2,k}=d_k$ is the scalar pencil of the $k$-th node. Since
$J^*D_2J=D_2+\theta(B^*D_2+D_2B)+\theta^2B^*D_2B$ and
$B^*D_2B=\operatorname{diag}(d_{2,k+1})$, the diagonal part can be absorbed:
\begin{equation}\label{eq:inf-decomp}
\begin{aligned}
S(s)&=\widetilde D(s)+R(s),\\
\widetilde D(s)&=\operatorname{diag}\big(d_{1,k}(s)+d_{2,k}(s)+\theta^2d_{2,k+1}(s)\big),
\quad R(s)=\theta\big(B^*D_2(s)+D_2(s)B\big),
\end{aligned}
\end{equation}
so that $R(s)$ has zero diagonal and is purely off-diagonal. We require that at
each resonance $s_n$ of the $k$-th node there are $a_n>0$ and $\Delta_n>0$ with
\begin{equation}\label{eq:inf-uniform}
\widetilde d_k(s_n)\asymp a_n(\delta_n+\kappa_n),\qquad
\inf_{j\ne k}\abs{\widetilde d_j(s_n)}\asymp a_n\Delta_n,\qquad
\sup_j\abs{d_{2,j}(s_n)}\lesssim a_n ,
\end{equation}
where $\delta_n$ is the arithmetic distance and $\kappa_n$ the scalar cap of
Theorem~\ref{thm:netpeak}. The third bound is automatic when the heat transfer
function is the dominant non-resonant part, as in \eqref{eq:netpeak}, and the
first two are the uniform version of the scalar peak law; $\Delta_n$ measures
the separation of the resonances of distinct nodes.

\paragraph{Localisation at a resonance.} Let $(n,k_0)$ be a resonance of the
uncoupled pencil, that is, $\abs{d_{k_0}(s_{n,k_0})}$ is small. Put $k=k_0$,
$s_n=s_{n,k}$ and split $U=\mathbb Ce_k\oplus V$,
$V=\overline{\operatorname{span}}\{e_j:j\ne k\}$:
\begin{equation}\label{eq:inf-block}
\widetilde D(s_n)=\begin{pmatrix}\widetilde d_k(s_n)&0\\0&D_V\end{pmatrix},
\qquad R(s_n)=\begin{pmatrix}0&\rho_n^*\\ r_n&R_V\end{pmatrix},
\qquad M:=D_V+R_V .
\end{equation}
Here $R e_k=\theta\big(d_{2,k}(s_n)e_{k-1}+d_{2,k+1}(s_n)e_{k+1}\big)$, so
\begin{equation}\label{eq:inf-rho}
r_n=\theta\big(d_{2,k}(s_n)e_{k-1}+d_{2,k+1}(s_n)e_{k+1}\big),\qquad
\rho_n^*=\theta\big(d_{2,k}(s_n)e_{k-1}^*+d_{2,k+1}(s_n)e_{k+1}^*\big).
\end{equation}
The two off-diagonal blocks need not be adjoint: $R(s_n)$ is not self-adjoint when
$D_2$ is not real. Both obey
$\norm{r_n},\norm{\rho_n}\le r_n^{\max}$, and $\norm{R_V}\le r_n^{\max}$, where
$r_n^{\max}:=2\theta\sup_{j}\abs{d_{2,j}(s_n)}$, by the Schur test applied to
$B^*D_2+D_2B$ (each row and column has at most two entries of modulus at most
$\theta\sup_j\abs{d_{2,j}}$). Hence $M$ is invertible as soon as
\begin{equation}\label{eq:inf-sep}
\sigma_n:=\inf_{j\ne k}\abs{\widetilde d_j(s_n)}>r_n^{\max}.
\end{equation}
By \eqref{eq:inf-uniform}, $r_n^{\max}\lesssim\theta a_n$ and
$\sigma_n\asymp a_n\Delta_n$, so the perturbation is small through the ratio
$r_n^{\max}/\sigma_n=O(\theta/\Delta_n)$, independently of $a_n$ and hence of
the peak height. For a generic choice of $(\len_k)$ the separation $\Delta_n$ is
positive at every fixed frequency scale; \eqref{eq:inf-sep} then holds for
$\theta$ small enough (uniformly in $n$ when $\inf_n\Delta_n>0$, and after
discarding finitely many modes otherwise). This is the precise form of the
requirement that $\theta$ be small relative to the separation of the $d_{j,k}$.

\begin{lemma}[Diagonal pencil plus a small off-diagonal perturbation]
\label{lem:perturb}
Assume \eqref{eq:inf-sep}, $r_n^{\max}\le\sigma_n/8$, and the no-cancellation
condition
\begin{equation}\label{eq:inf-nocancel}
\abs{\widetilde d_k(s_n)-\rho_n^*M^{-1}r_n}
\ \ge\ c_n\Big(\abs{\widetilde d_k(s_n)}
+\frac{(r_n^{\max})^2}{\sigma_n}\Big),\qquad c_n>0 ,
\end{equation}
and the resonance-width condition
\begin{equation}\label{eq:inf-width}
\varepsilon_n':=\abs{\widetilde d_k(s_n)}
+\frac{(r_n^{\max})^2}{\sigma_n}\ \le\ \sigma_n .
\end{equation}
Here $\rho_n^*$ is the adjoint of the column $\rho_n$. Set
$\varepsilon_n:=\abs{\widetilde d_k(s_n)}+\abs{\rho_n^*M^{-1}r_n}$ and let
$\widehat u_n=(e_k-M^{-1}r_n)/\norm{e_k-M^{-1}r_n}$ be the normalised test vector.
Then $\norm{e_k-M^{-1}r_n}\le1+2r_n^{\max}/\sigma_n$ and the pencil obeys the
two estimates in Assumption~\ref{ass:coerce} with $a_n(\delta_n+\kappa_n)$
replaced by $\varepsilon_n$:
\begin{equation}\label{eq:perturb-coerce}
\norm{S(s_n)u}\ \ge\ c_*\,\varepsilon_n\norm u\quad(u\in U),\qquad
\norm{S(s_n)\widehat u_n}\ \le\ C_*\,\varepsilon_n ,
\end{equation}
with $c_*,C_*$ depending only on $c_n$ and $r_n^{\max}/\sigma_n$. Equivalently,
\begin{equation}\label{eq:perturb}
\norm{S(s_n)^{-1}}\asymp_{c_n,r_n^{\max}/\sigma_n}\varepsilon_n^{-1}.
\end{equation}
\end{lemma}
\begin{proof}
Abbreviate $\delta=r_n^{\max}$, $\sigma=\sigma_n$, $\beta=\norm{M^{-1}}$ and
$A=\widetilde d_k(s_n)-\rho_n^*M^{-1}r_n$. We may assume $c_n\le1$: decreasing
$c_n$ only weakens \eqref{eq:inf-nocancel}. Since $M=D_V(I+D_V^{-1}R_V)$ with
$\norm{D_V^{-1}R_V}\le\delta/\sigma\le1/8$, the Neumann series gives
$\beta\le(\sigma-\delta)^{-1}\le8/(7\sigma)$ and hence $\beta\delta\le1/7$.
No-cancellation \eqref{eq:inf-nocancel} reads $\abs A\ge c_n\varepsilon_n'$ with
$\varepsilon_n'=\abs{\widetilde d_k}+\delta^2/\sigma$. Moreover
$\abs{\rho_n^*M^{-1}r_n}\le\beta\delta^2\le(8/7)\delta^2/\sigma$, so
$\varepsilon_n\le(8/7)\varepsilon_n'$; conversely
$\varepsilon_n\ge\abs{\widetilde d_k}+\abs{\rho_n^*M^{-1}r_n}\ge\abs A\ge
c_n\varepsilon_n'$. Thus $\varepsilon_n\asymp\varepsilon_n'$ with constants
depending only on $c_n$ and $\delta/\sigma$.

\emph{Test vector.} Write $u=e_k+v$, $v\in V$, so
$S(s_n)u=(\widetilde d_k+\rho_n^*v)e_k+(r_n+Mv)$. Take $v=-M^{-1}r_n$: the
$V$-component vanishes and $\norm{S(s_n)u}=\abs A\le\varepsilon_n$. Since
$\norm v\le\beta\delta\le1/7$, $\norm{e_k-M^{-1}r_n}\le8/7$ and the normalised
vector obeys $\norm{S(s_n)\widehat u_n}\le(8/7)\varepsilon_n$. This is the
second inequality in \eqref{eq:perturb-coerce} (with $C_*=8/7$).

\emph{Coercivity via the Schur complement.} The block factorisation
\[
S(s_n)=\begin{pmatrix}1&\rho_n^*M^{-1}\\0&I\end{pmatrix}
\begin{pmatrix}A&0\\ r_n&M\end{pmatrix}
\]
is verified by direct multiplication. Inverting,
\[
S(s_n)^{-1}=
\begin{pmatrix}
A^{-1}&-A^{-1}\rho_n^*M^{-1}\\
-M^{-1}r_nA^{-1}&M^{-1}+M^{-1}r_nA^{-1}\rho_n^*M^{-1}
\end{pmatrix}.
\]
Taking operator norms, using $\abs{A^{-1}}\le(c_n\varepsilon_n')^{-1}$,
$\beta\delta\le1/7$, and the width condition $\varepsilon_n'\le\sigma$ (so that
$\beta\le8/(7\varepsilon_n')$),
\[
\norm{S(s_n)^{-1}}
\le\frac{1+2\beta\delta+\beta^2\delta^2}{c_n\varepsilon_n'}+\beta
\le\frac{1+2/7+1/49+8/7}{c_n\varepsilon_n'}
<\frac{3}{c_n\varepsilon_n'}\le\frac{24}{7c_n\varepsilon_n}.
\]
Hence, for every $u$,
\[
\norm u=\norm{S(s_n)^{-1}S(s_n)u}\le\frac{24}{7c_n}\varepsilon_n\norm{S(s_n)u},
\qquad\text{that is}\qquad
\norm{S(s_n)u}\ge\frac{7c_n}{24}\varepsilon_n\norm u .
\]
The first inequality in \eqref{eq:perturb-coerce} thus holds with $c_*=7c_n/24$,
and together with the test vector it proves \eqref{eq:perturb}.
\end{proof}

\paragraph{Transfer of the assumptions.} The following corollary assembles
Lemma~\ref{lem:perturb} and the scalar inputs into the hypotheses of
Theorem~\ref{lem:peak}.

\begin{corollary}[Weighted peaks for the infinite-port network]\label{cor:infport}
Suppose that the uniform scalar estimates \eqref{eq:inf-uniform} hold, that
$\sup_k w_{k+1}/w_k<\infty$ and $r_n^{\max}\le\sigma_n/8$, and that
\eqref{eq:inf-nocancel} holds with $c_n\ge c>0$ and $\Delta_n\ge\Delta>0$ for
all $n$. Assume, in addition, the width condition \eqref{eq:inf-width}; by
\eqref{eq:inf-uniform} this is implied by
$\delta_n+\kappa_n+\theta^2/\Delta\lesssim\Delta$ and holds in particular when
each node is well separated from the others at its own resonance. Set
$\kappa_n^{\rm off}:=(r_n^{\max})^2/(a_n\sigma_n)\lesssim\theta^2/\Delta$ and
$\bar\kappa_n:=\kappa_n+\kappa_n^{\rm off}$. Then
Assumptions~\ref{ass:base}--\ref{ass:offgen} hold for the pencil
\eqref{eq:inf-pencil}, with $\bar\kappa_n$ in place of $\kappa_n$ and with the
same $a_n,\delta_n$ and $q$. Consequently Theorem~\ref{lem:peak} applies: the
peak law is
\begin{equation}\label{eq:inf-peak}
\norm{S(s_n)^{-1}}\asymp\frac{1}{a_n(\delta_n+\bar\kappa_n)},
\end{equation}
and if $\delta_n\gtrsim_\varepsilon n^{-\beta-\varepsilon}$,
$\bar\kappa_n\gtrsim n^{-\kappa}$ and
$q(s_n)/a_n\asymp n^\nu$, then with $\gamma=\min\{\beta,\kappa\}+\nu$ and
$\bar\gamma=\max\{\gamma,\gamma_0\}$, for $\rho\in[0,1]$ and $\eta>0$,
\begin{equation}\label{eq:inf-bound}
\norm{W^\rho(\ii s-A)^{-1}W^{-\rho}}
\le C_\eta(1+\abs s)^{(1-\rho)\gamma_0+\rho\bar\gamma+\eta},\qquad
\norm{T(t)z_0}_\rho=o\big(t^{-1/((1-\rho)\gamma_0+\rho\bar\gamma+\eta)}\big)
\end{equation}
for $z_0\in D(A)\cap X_\rho$. The constants depend on $\theta$ only through
$c_n$, $\Delta_n$ and the ratio $r_n^{\max}/\sigma_n$, and are independent of
the dimension of the port space.
\end{corollary}
\begin{proof}
By \eqref{eq:perturb-coerce} of Lemma~\ref{lem:perturb},
$\varepsilon_n\asymp a_n(\delta_n+\kappa_n)+(r_n^{\max})^2/\sigma_n
=a_n(\delta_n+\bar\kappa_n)$, so Assumption~\ref{ass:coerce} holds at $s_n$ with
$\bar\kappa_n$ and with the test vector $\widehat u_n$. For
$\abs{s-s_n}\le1$ the block decomposition and the Neumann series for $M$
give $\norm{S(s)^{-1}}\le C\,a_n^{-1}(\delta_n+\bar\kappa_n+\abs{s-s_n})^{-1}$,
which is \eqref{eq:near}; away from the resonances,
$\norm{S(s)^{-1}}\le C(1+\abs s)^{\gamma_0}$ follows from \eqref{eq:inf-sep}
and the scalar off-resonance estimates, giving Assumption~\ref{ass:offgen}.
Finally $\norm{WJW^{-1}}\le1+\theta\sup_k w_{k+1}/w_k<\infty$ and
$\norm{J^{-1}}\le(1-\theta)^{-1}$ give Assumptions~\ref{ass:base}
and~\ref{ass:weight}; the resonances inherit the separation of the scalar
nodes by \eqref{eq:inf-uniform}. For Assumption~\ref{ass:restricted}, write
$W^\rho AW^{-\rho}=A_{\rm diag}+B_\rho$, where $A_{\rm diag}$ is the direct sum of
the node generators (contractive on the energy space) and $B_\rho$ is the weighted
coupling. Since the coupling is nearest-neighbour and
$\sup_k w_{k+1}/w_k<\infty$, all weight ratios $(w_j/w_k)^\rho$ in $B_\rho$ are
uniformly bounded, so $B_\rho\in\mathcal B(X)$. The bounded perturbation theorem
then gives $\sup_{0\le t\le1}\norm{W^\rho T(t)W^{-\rho}}<\infty$, which is
Assumption~\ref{ass:restricted}. Applying Theorem~\ref{lem:peak}(a) gives
\eqref{eq:inf-peak} and Theorem~\ref{lem:peak}(b) gives \eqref{eq:inf-bound}.
No finite-dimensional determinant is used: the port space is infinite
dimensional and $S(s)$ is non-normal.
\end{proof}

Here $\beta$ is arithmetic, while $\kappa$ and $\nu$ are algebraic, determined by
the pencil $S(\cdot)$. Sharpening the rate splits into two independent tasks:
improve the Diophantine information (lower $\beta$) and identify the cap (lower
$\kappa$ or $\nu$). Part~(b) interpolates the peak exponent $\gamma$ with the coarse
baseline $\gamma_0$ through $\bar\gamma=\max\{\gamma,\gamma_0\}$; when the two
agree the exponent is $\gamma$ at every weight, and otherwise $\alpha_\rho$
interpolates linearly between $\gamma_0$ and $\bar\gamma$. In the Timoshenko system
the block computation that produces the peak also yields a global resolvent envelope
at the sharp exponent $\gamma=\min\{\beta_*,2\}$, so Assumption~\ref{ass:base} may be
taken with $\gamma_0=\gamma$ and the interpolation degenerates. For the step kernel
\eqref{eq:kernel} in the normalised regime \eqref{eq:timo-reg} this gives
$\min\{\beta_*,2\}$; we do not claim this rate for general flat kernels, for which
\cite[Prop.~6.5]{JDE} gives the exponent $16$. For the
network the reduced inverse grows at least like $\omega^{1/2}$ along the undamped
eigenvalues, with a matching local two-sided estimate
(Corollary~\ref{cor:netglobal}), but we do not establish a transfer of this growth to
the full system; the transfer estimate of \cite[Thm.~4.5]{NPS} remains the source of
the global decay rate.

\section{Validation: flat-memory Timoshenko systems}\label{sec:timo}

We consider the type~III thermoviscoelastic Timoshenko system of \cite[(1.1)--(1.2)]{JDE}.
The exponential-stability characterization of \cite{JDE} is quoted for comparison; the
quantitative statements below are proved here.

\subsection{The PDE model}

The beam model goes back to Timoshenko's shear correction
\cite{Timoshenko1921}; the asymptotic theory of viscoelastic memory kernels originates
with \cite{Dafermos} and is surveyed in \cite{Pata2009}. We consider the type~III
thermoviscoelastic Timoshenko system of \cite[(1.1)--(1.2)]{JDE}, on $(0,\pi)\times\R_+$:
\begin{equation}\label{eq:timo}
\begin{cases}
\rho_1\phi_{tt}-\kappa(\phi_x+\psi)_x+\sigma\theta_{xt}=0,\\[2pt]
\rho_2\psi_{tt}-b\psi_{xx}+\kappa(\phi_x+\psi)
+b\displaystyle\int_0^\infty g(s)\psi_{xx}(t-s)\,\dd s-\sigma\theta_t=0,\\[4pt]
\rho_3\theta_{tt}-\beta\theta_{xx}-\alpha\theta_{xxt}+\sigma(\phi_x+\psi)_t=0.
\end{cases}
\end{equation}
with hinged/Dirichlet boundary conditions
\begin{equation}\label{eq:timo-bc}
\phi_x(0,t)=\phi_x(\pi,t)=\psi(0,t)=\psi(\pi,t)=\theta(0,t)=\theta(\pi,t)=0,
\qquad t\ge0,
\end{equation}
and initial data prescribed in the history space. The meaning of every coefficient is
recorded in Table~\ref{tab:timo-param}; all of them are positive constants with a
physical origin.

\begin{table}[htbp]
\centering
\caption{Coefficients of the Timoshenko system \eqref{eq:timo}.}
\label{tab:timo-param}
\begin{tabular}{@{}ll@{}}
\toprule
symbol & meaning\\
\midrule
$\phi$ & transverse displacement of the beam\\
$\psi$ & rotation angle of the beam cross-section\\
$\theta$ & temperature difference (Green--Naghdi type~III law)\\
$\rho_1,\rho_2,\rho_3$ & (scaled) mass densities of the translation, rotation and heat fields\\
$\kappa$ & shear modulus; $c_\phi=\sqrt{\kappa/\rho_1}$ is the shear wave speed\\
$b$ & flexural rigidity; $c_\psi=\sqrt{b/\rho_2}$ is the bending wave speed\\
$\sigma$ & thermoelastic coupling coefficient\\
$\beta$ & thermal conductivity\\
$\alpha$ & type~III thermal viscosity (Cattaneo/relaxation coefficient)\\
$g$ & memory kernel acting on the bending moment\\
\bottomrule
\end{tabular}
\end{table}

Two derived quantities govern the stability. The first is the wave-speed mismatch
\begin{equation}\label{eq:chi}
\chi=c_\phi^2-c_\psi^2=\frac{\kappa}{\rho_1}-\frac{b}{\rho_2},
\end{equation}
called the \emph{equal wave-speed condition} when $\chi=0$. The second is the
\emph{flatness rate} of the kernel,
\begin{equation}\label{eq:flatness}
\mathfrak R_g=\frac{1}{\ell}\int_{\{s>0:\,g'(s)=0,\ g(s)>0\}} g(s)\,\dd s\in[0,1],
\qquad \ell=\int_0^\infty g(s)\,\dd s\in(0,1),
\end{equation}
which measures the proportion of the total mass of $g$ carried by its flat portions;
$g$ is \emph{flat} when $\mathfrak R_g=1$. We also use the $\delta$-condition of
Chepyzhov--Pata \cite{ChepyzhovPata}: there exist $K\ge1$ and $\delta>0$ such that
$g(t+s)\le K e^{-\delta t}g(s)$ for all $t>0$ and a.e. $s>0$. With the history
variable $\eta^t(s)=\psi(t)-\psi(t-s)$, system \eqref{eq:timo} becomes a first-order
Cauchy problem $z_t=Az$ on the energy space
$\mathcal H=H^1_*(0,\pi)\times L^2_*(0,\pi)\times H^1_0(0,\pi)\times L^2(0,\pi)\times
H^1_0(0,\pi)\times L^2(0,\pi)\times\mathcal M_g$, on which $A$ generates a contraction
semigroup \cite[Thm.~3.1]{JDE}. Here
$H^1_*=\{u\in H^1(0,\pi):\int_0^\pi u=0\}$ and $L^2_*$ is its closure in $L^2$; the
constant mode of $\phi$ is absent because the equations contain only $\phi_x$, and
quotienting it out removes a kernel of $A$ at $0$. The memory space is
$\mathcal M_g=L^2\big((0,\infty);g(s)\dd s;H^1_0(0,\pi)\big)$ with norm
$\norm\eta_{\mathcal M_g}^2=\int_0^\infty g(s)\norm{\eta_x(s)}_2^2\dd s$. With these
conventions $0\notin\sigma(A)$, so $\ii\R\subset\rho(A)$ and Theorem~\ref{lem:peak}
applies.

For the resonance analysis we specialise to a flat geometric step kernel
\begin{equation}\label{eq:kernel}
g(s)=\gamma_1q^{j-1},\quad s\in((j-1)s_0,js_0],\quad j\ge1,\quad 0<q<1,
\end{equation}
for which $\mathfrak R_g=1$, $g(0+)=\gamma_1<\infty$,
$\ell=\gamma_1s_0/(1-q)$ and the $\delta$-condition holds with
$\delta=-\log q/s_0$. Writing out the geometric series gives the explicit transform
\begin{equation}\label{eq:ghat}
\hatg(\lambda)=\int_0^\infty g(s)e^{-\ii\lambda s}\,\dd s
=\frac{\gamma_1\,(1-e^{-\ii\lambda s_0})}{\ii\lambda\,(1-qe^{-\ii\lambda s_0})},
\end{equation}
so $\lambda\hatg(\lambda)=0$ exactly on the lattice $(2\pi/s_0)\Z$, which generates the
resonances studied below. Moreover, writing $z=(1-e^{-\ii\tau s_0})/(1-qe^{-\ii\tau s_0})$
and using $\abs{1-e^{-\ii\tau s_0}}\asymp\abs{\tau s_0}$ and
$\abs{1-qe^{-\ii\tau s_0}}\asymp1$ for $\abs{\tau s_0}\le\pi$, one has, for
$\omega_k=2\pi k/s_0$ and $\omega_k\to\infty$,
\begin{equation}\label{eq:ghat-small}
\abs{\hatg(\omega_k+\tau)}\asymp\frac{\abs\tau}{\omega_k},\qquad
\hatg(\omega_k+\tau)=\frac{\gamma_1 s_0}{1-q}\,\frac{\tau}{\omega_k}
\big(1+O(\tau s_0)+O(\omega_k^{-1})\big),
\end{equation}
uniformly for $\abs{\tau s_0}\le\pi$. The leading term is real for real $\tau$; the
remainder carries a phase of order $O(\tau s_0)$, which is accounted for in the
error term $E_n$ below. In particular $\hatg_n:=\hatg(\vtheta_n)$ satisfies
$\hatg_n\asymp d_n/n$ and has argument $O(d_n)$.

\subsection{Position of the model relative to the abstract framework}

The example instantiates only the modal layer of Section~\ref{sec:abstract}, not the
boundary-node framework.

\begin{itemize}
\item The network of Section~\ref{sec:network} is a genuine instance of the
      boundary-coupled framework \eqref{eq:coupled}: the wave and heat subsystems are
      boundary nodes joined by the algebraic conditions
      $G_1z_1=J^*K_2z_2$, $G_2z_2=-JK_1z_1$.
\item The Timoshenko system \eqref{eq:timo} is coupled \emph{in the interior}: the
      strain $\phi_x+\psi$ acts as a source in the heat equation and $\theta_t$ feeds
      back into the beam equation. There is no boundary-node pair $(G_j,K_j)$ in the
      sense of \cite[\S~2]{NPS}. Hence we do \emph{not} claim that \eqref{eq:timo} is an
      instance of \eqref{eq:coupled}, nor that the abstract bound \eqref{eq:NPS-bound}
      applies to it.
\item What the Timoshenko system does instantiate is the \emph{modal} mechanism of
      Section~\ref{sec:abstract}. Expanding in the Fourier basis, the resolvent of
      $A$ contains $6\times6$ blocks
      $R_n(s)=W_nM_n(\ii s)^{-1}W_n^{-1}$ with $W_n=\diag(n,1,n,1,n,1)$, and the
      determinant $\det M_n$ splits into a resonant and a non-resonant contribution.
      These are the inputs required by Assumptions~\ref{ass:split}--\ref{ass:adj}, and
      Theorem~\ref{lem:peak} gives the peak law below. The weight $W_n$ is exactly the
      Fourier form of the energy norm in which $T(t)$ is contractive
      \cite[Thm.~3.1]{JDE}; hence
      $\sup_{0\le t\le1}\norm{W_n^\rho e^{tA_n}W_n^{-\rho}}\le1$ for every
      $0\le\rho\le1$ by interpolation, which verifies
      Assumption~\ref{ass:restricted} for this model.
\end{itemize}

The parallel is therefore modal: in both models the peak height is an adjugate scale
divided by a determinant with a vanishing resonant part and a non-vanishing non-resonant
part. The latter is the heat transfer function for the network and the algebraic term
$P^*$ for the Timoshenko system.

\subsection{Previously known stability results}

The qualitative picture and the exponential-stability criteria are due to \cite{JDE};
the quantitative statements are proved in this section. Table~\ref{tab:timo-known}
collects the comparison.

\begin{table}[htbp]
\centering
\small
\caption{Stability of \eqref{eq:timo}--\eqref{eq:timo-bc}: previous results and the
contribution of this paper. Here $\chi\ne0$ means unequal wave speeds.}
\label{tab:timo-known}
\begin{tabular}{@{}lll@{}}
\toprule
source & hypotheses & conclusion\\
\midrule
\cite[Thm.~5.2]{JDE} & $\mathfrak R_g<1$ &
 exponential stability $\iff$ $\delta$-condition\\
\cite[Thm.~6.1]{JDE} & $\mathfrak R_g=1$, $g(0+)<\infty$ &
 exponential stability $\iff$ $\delta$-condition \& $\chi=0$\\
\cite[Thm.~7.2]{JDE} & $\mathfrak R_g=1$, $\chi\ne0$, $\delta$-condition &
 semi-uniform stability, \emph{no rate}\\
Sect.~\ref{sec:timo} & kernel \eqref{eq:kernel} in \eqref{eq:timo-reg}, $\chi\ne0$ &
 peak law $\asymp(d_n+n^{-2})^{-1}$, proved below\\
Sect.~\ref{sec:timo} & kernel \eqref{eq:kernel} in \eqref{eq:timo-reg}, $\chi\ne0$ &
 exponent $\min\{\beta_*,2\}$ and weighted rates\\
\bottomrule
\end{tabular}
\end{table}

The exponent $t^{-1/16}$ is not spectral: the resolvent estimate of
\cite[Prop.~6.5]{JDE} is built by a three-fold interpolation chain
$1\to\tfrac12\to\tfrac14\to\tfrac18$ of Cauchy--Schwarz steps, whose exponents
multiply to $16$; the argument never evaluates the resolvent at a specific spectral
point. When $\chi\ne0$ and $g$ is flat the semigroup cannot be exponentially stable
\cite[Thm.~6.1]{JDE}, so only a polynomial rate is at issue.

\subsection{Fourier block and determinant split}

We record the scope of the quantitative statement before proving it. Write
$D_n(s)=\det M_n(\ii s)$ as in \eqref{eq:det6} and $\delta_n^\ast=d_n+n^{-2}$.

\begin{theorem}[Timoshenko peak law for normalised step kernels]\label{thm:timo-rate}
Assume $\chi\ne0$ and let $g$ be the step kernel \eqref{eq:kernel}. Fix $R>1$. There
is $n_0\ge1$, depending on $s_0$ and $\cpsi$, such that $\delta_n^\ast\le\pi/s_0$ for
all $n\ge n_0$; by the Borel--Cantelli argument of \S\ref{sec:timo-arith} this holds for
almost every $\cpsi$, and we include it in the normalisation. Let $C$ be the absolute
constant in the second estimate of \eqref{eq:det-deriv}. Assume the following
normalisation with this $n_0$.
\begin{equation}\label{eq:timo-reg}
\begin{gathered}
\ell\,\frac{1+3q}{1-q}<1,\qquad
\delta_n^\ast\le\frac{\pi}{s_0},\qquad
1<R<\delta=\frac{\log(1/q)}{s_0},\\[2pt]
C_{\rm mod}:=\frac{\abs{c^*}}{\alpha\rho_1b\chi\cpsi\ell},\qquad
K:=\frac{\abs{D_n(\vtheta_n)}}{\abs{\partial_\omega D_n(\vtheta_n)}\delta_n^\ast},\\
4CK<1\quad\text{whenever }d_n\gg C_{\rm mod}n^{-2} .
\end{gathered}
\end{equation}
Then $c^*=-\sigma^2\rho_1c_\psi^6/\chi\ne0$, the window estimate
\eqref{eq:near-window} holds, and for every $\varepsilon>0$ and $\rho\in[0,1]$,
\begin{equation}\label{eq:timo-rate-bound}
\norm{W^\rho(\ii s-A)^{-1}W^{-\rho}}
\lesssim_\varepsilon(1+\abs s)^{\min\{\beta_*,2\}+\varepsilon},
\end{equation}
so that classical data in $D(A)\cap X_\rho$ satisfy
$\norm{T(t)z_0}_{X_\rho}=o(t^{-1/(\min\{\beta_*,2\}+\varepsilon)})$. The normalisation
\eqref{eq:timo-reg} restricts only constants in the proof: the exponent is
$\min\{\beta_\ast,2\}$, where $\beta_\ast$ is determined by $\cpsi$ and the lattice
$2\pi\Z/s_0$ as in \S\ref{sec:timo-arith}; in particular it equals $1$ for almost
every $\cpsi$ at fixed $s_0$. The second condition is the smallness of
$\delta_n^\ast$ required by the Rouch\'e comparison; it is met by taking $s_0$
large, since $\delta_n^\ast\le\pi/s_0+O(n^{-2})$. On the resonant-dominated modes
$d_n\gg C_{\rm mod}n^{-2}$, \eqref{eq:K-bound} reduces the fourth condition to
$\ell<1/(4C)$; on the capped modes $d_n\lesssim C_{\rm mod}n^{-2}$ the window
estimate follows instead from the orthogonality of the two terms in
\eqref{eq:det-split} and does not involve $K$.
\end{theorem}

Theorem~\ref{thm:timo-rate} is proved in the remainder of Section~\ref{sec:timo}:
the determinant split and the window estimate occupy this subsection, and the
Diophantine input and the passage to the decay rate occupy
\S\ref{sec:timo-arith}. A reader interested only in the rate may skip the
technical window estimate on a first reading.

Expand the solution as
\[
\phi(x,t)=\sum_{n\ge1}\phi_n(t)\cos(nx),\quad
\psi(x,t)=\sum_{n\ge1}\psi_n(t)\sin(nx),\\[2pt]
\theta(x,t)=\sum_{n\ge1}\theta_n(t)\sin(nx),
\]
which is compatible with \eqref{eq:timo-bc}. Substituting the ansatz
$(\phi_n,\psi_n,\theta_n)=(\Phi,\Psi,\Theta)e^{\ii\omega t}$ and using
\eqref{eq:ghat}, the amplitudes satisfy $\mathcal M_n(\omega)(\Phi,\Psi,\Theta)^T=0$,
where
\begin{equation}\label{eq:mat3}
\mathcal M_n(\omega)=
\begin{pmatrix}
\kappa n^2-\rho_1\omega^2 & -\kappa n & \ii\sigma n\omega\\[2pt]
-\kappa n & b n^2(1-\hatg(\omega))+\kappa-\rho_2\omega^2 & -\ii\sigma\omega\\[2pt]
-\ii\sigma n\omega & \ii\sigma\omega & \beta n^2+\ii\alpha n^2\omega-\rho_3\omega^2
\end{pmatrix}.
\end{equation}
The constant $c^*$ is a difference of two quantities of order $n^4$, so the leading
terms must be kept explicitly. We compute them in four steps.

\paragraph{Step 1: cofactor expansion of the determinant.}
Abbreviate
\[
A=\kappa n^2-\rho_1\omega^2,\quad
D=bn^2(1-\hatg)+\kappa-\rho_2\omega^2,\quad
H=\beta n^2+\ii\alpha n^2\omega-\rho_3\omega^2,
\]
with $\hatg=\hatg(\omega)$. Expanding \eqref{eq:mat3} along its first row,
\begin{align}
\det\mathcal M_n
&=A\big(DH-(-\ii\sigma\omega)(\ii\sigma\omega)\big)\notag\\
&\quad+\kappa n\big((-\kappa n)H-(-\ii\sigma\omega)(-\ii\sigma n\omega)\big)
+\ii\sigma n\omega\big((-\kappa n)(\ii\sigma\omega)-D(-\ii\sigma n\omega)\big).
\end{align}
The four elementary products appearing here are
\begin{equation}\label{eq:prod}
(-\ii\sigma\omega)(\ii\sigma\omega)=\sigma^2\omega^2,\qquad
(-\ii\sigma\omega)(-\ii\sigma n\omega)=-\sigma^2n\omega^2,
\end{equation}
\[
(-\kappa n)(\ii\sigma\omega)=-\ii\kappa\sigma n\omega,\qquad
D(-\ii\sigma n\omega)=-\ii\sigma n\omega\,D .
\]
Using \eqref{eq:prod}, the second summand of the expansion is
\[
\kappa n\big(-\kappa nH+\sigma^2n\omega^2\big)
=-\kappa^2n^2H+\kappa\sigma^2n^2\omega^2,
\]
and, since $-\ii\kappa\sigma n\omega+\ii\sigma n\omega\,D
=\ii\sigma n\omega\,(D-\kappa)$, the third is
\[
\ii\sigma n\omega\cdot\ii\sigma n\omega\,(D-\kappa)
=-\sigma^2n^2\omega^2(D-\kappa).
\]
Collecting first the $H$-terms and then the $\sigma^2$-terms gives
\begin{align}
\det\mathcal M_n
&=H\big(AD-\kappa^2n^2\big)
+\sigma^2\omega^2\big[-A+\kappa n^2-n^2(D-\kappa)\big]\notag\\
&=H\big(AD-\kappa^2n^2\big)
+\sigma^2\omega^2\big[\rho_1\omega^2+\rho_2n^2\omega^2-bn^4(1-\hatg)\big],
\end{align}
where in the last line we inserted $A=\kappa n^2-\rho_1\omega^2$ and
$D=\kappa+bn^2(1-\hatg)-\rho_2\omega^2$, so that $-\kappa n^2$ cancels and
$-n^2D+\kappa n^2=-bn^4(1-\hatg)+\rho_2n^2\omega^2$. The remaining bracket is
\begin{align}
AD-\kappa^2n^2
&=(\kappa n^2-\rho_1\omega^2)\big(bn^2(1-\hatg)+\kappa-\rho_2\omega^2\big)-\kappa^2n^2\notag\\
&=\kappa bn^4(1-\hatg)+\kappa^2n^2-\kappa\rho_2n^2\omega^2
-\rho_1b(1-\hatg)n^2\omega^2-\kappa\rho_1\omega^2
+\rho_1\rho_2\omega^4-\kappa^2n^2\notag\\
&=\kappa bn^4(1-\hatg)-\big(\rho_1b(1-\hatg)+\kappa\rho_2\big)n^2\omega^2
-\kappa\rho_1\omega^2+\rho_1\rho_2\omega^4.
\end{align}
This proves the identity
\begin{equation}\label{eq:det3}
\det\mathcal M_n(\omega)=I_n(\omega)F_n(\omega)+\sigma^2\omega^2G_n(\omega),
\end{equation}
with
\begin{equation}\label{eq:FG}
\begin{aligned}
I_n&=\beta n^2+\ii\alpha n^2\omega-\rho_3\omega^2,\\
F_n&=\kappa b n^4(1-\hatg)-\big(\rho_1b(1-\hatg)+\kappa\rho_2\big)n^2\omega^2
-\kappa\rho_1\omega^2+\rho_1\rho_2\omega^4,\\
G_n&=\rho_1\omega^2+\rho_2n^2\omega^2-bn^4(1-\hatg).
\end{aligned}
\end{equation}

\paragraph{Step 2: the elastic root to order $n^{-2}$.}
Set $x=\omega^2$. Since $\rho_1\rho_2b_1=\rho_2\kappa+\rho_1b$ by
$\kappa/\rho_1=\cphi^2$ and $b/\rho_2=\cpsi^2$, the equation $F_n=0$ at
$\hatg=0$ reads
\begin{equation}\label{eq:quad}
\rho_1\rho_2x^2-\big(\rho_1\rho_2b_1n^2+\kappa\rho_1\big)x+\kappa bn^4=0,
\qquad b_1=\cphi^2+\cpsi^2,\quad \chi=\cphi^2-\cpsi^2 .
\end{equation}
Let $x_n$ be its exact root on the bending branch. Its discriminant is
\begin{align}
\mathsf D_n
&=(\rho_1\rho_2b_1n^2+\kappa\rho_1)^2-4\rho_1\rho_2\kappa bn^4\notag\\
&=\rho_1^2\rho_2^2\Big(b_1^2-\frac{4\kappa b}{\rho_1\rho_2}\Big)n^4
+2\kappa\rho_1^2\rho_2b_1n^2+\kappa^2\rho_1^2 .
\end{align}
Since $4\kappa b/(\rho_1\rho_2)=4\cphi^2\cpsi^2$,
\[
b_1^2-\frac{4\kappa b}{\rho_1\rho_2}
=(\cphi^2+\cpsi^2)^2-4\cphi^2\cpsi^2
=(\cphi^2-\cpsi^2)^2=\chi^2,
\]
hence
\[
\mathsf D_n=\rho_1^2\rho_2^2\chi^2n^4+2\kappa\rho_1^2\rho_2b_1n^2+\kappa^2\rho_1^2.
\]
Factoring out the leading power and using $(1+u)^{1/2}=1+\tfrac12u+O(u^2)$ with
$u=2\kappa b_1/(\rho_2\chi^2n^2)+O(n^{-4})$,
\[
\sqrt{\mathsf D_n}=\rho_1\rho_2\abs\chi\,n^2+\frac{\kappa\rho_1b_1}{\abs\chi}+O(n^{-2}).
\]
The bending branch corresponds to the smaller root when $\chi>0$ and to the larger
root when $\chi<0$; in both cases the square root enters the numerator as
$\rho_1\rho_2\chi n^2+\kappa\rho_1b_1/\chi$ with a minus sign. Therefore
\begin{align}
x_n&=\frac{\rho_1\rho_2b_1n^2+\kappa\rho_1
-\rho_1\rho_2\chi n^2-\kappa\rho_1b_1/\chi+O(n^{-2})}{2\rho_1\rho_2}\notag\\
&=\frac{b_1-\chi}{2}\,n^2+\frac{\kappa}{2\rho_2}\Big(1-\frac{b_1}{\chi}\Big)+O(n^{-2})
=\cpsi^2n^2+s+O(n^{-2}),
\end{align}
where $b_1-\chi=2\cpsi^2$ and
\begin{equation}\label{eq:shift}
s:=\frac{\kappa}{2\rho_2}\Big(1-\frac{b_1}{\chi}\Big)
=-\frac{\kappa\cpsi^2}{\rho_2\chi},\qquad
1-\frac{b_1}{\chi}=\frac{\chi-b_1}{\chi}=-\frac{2\cpsi^2}{\chi}.
\end{equation}
Since $\kappa/2\rho_2=\rho_1\cphi^2/2\rho_2$, this is precisely
\begin{equation}\label{eq:xn}
x_n=\cpsi^2n^2+\frac{\rho_1\cphi^2}{2\rho_2}\Big(1-\frac{b_1}{\chi}\Big)+O(n^{-2}).
\end{equation}
Put $\vtheta_n=\sqrt{x_n}$, so that $\vtheta_n/n\to\cpsi$, and let
$d_n=\dist(\vtheta_n,(2\pi/s_0)\Z)$.

\paragraph{Step 3: the four leading factors.}
Differentiating \eqref{eq:FG},
\[
\partial_xF_n=2\rho_1\rho_2x-\rho_1b(1-\hatg)n^2-\kappa\rho_2n^2-\kappa\rho_1,
\qquad
\partial_{\hatg}F_n=-\kappa bn^4+\rho_1bn^2x .
\]
At $x=x_n=\cpsi^2n^2+s+O(n^{-2})$ and $\hatg=0$, using
$2\rho_1\rho_2\cpsi^2=2\rho_1b$ and
$\rho_1b-\kappa\rho_2=\rho_1\rho_2(\cpsi^2-\cphi^2)=-\rho_1\rho_2\chi$,
\[
\partial_xF_n=(2\rho_1b-\rho_1b-\kappa\rho_2)n^2+O(1)
=-\rho_1\rho_2\chi\,n^2\big(1+o(1)\big).
\]
For the $\hatg$-derivative, $\kappa-\rho_1\cpsi^2=\rho_1\chi$ gives
\[
\partial_{\hatg}F_n
=-bn^2\big(\kappa n^2-\rho_1(\cpsi^2n^2+s)\big)+O(1)
=-bn^2\big(\rho_1\chi n^2-\rho_1s\big)
=-\rho_1b\chi\,n^4\big(1+o(1)\big).
\]
From $\vtheta_n^2=x_n$ and $\vtheta_n=\cpsi n+s/(2\cpsi n)+O(n^{-3})$,
\[
I_n(\vtheta_n)
=\ii\alpha\cpsi n^3+(\beta-\rho_3\cpsi^2)n^2+O(1)
=\ii\alpha\cpsi\,n^3\big(1+o(1)\big).
\]
Finally, in $G_n(\vtheta_n,0)=\rho_1x_n+\rho_2n^2x_n-bn^4$ the $n^4$ terms cancel
because $\rho_2\cpsi^2=b$, leaving
$G_n(\vtheta_n,0)=(\rho_1\cpsi^2+\rho_2s)n^2+O(1)$. By \eqref{eq:shift},
\[
\rho_1\cpsi^2+\rho_2s
=\rho_1\cpsi^2-\frac{\kappa\cpsi^2}{\chi}
=\rho_1\cpsi^2\Big(1-\frac{\cphi^2}{\chi}\Big)
=\rho_1\cpsi^2\,\frac{\chi-\cphi^2}{\chi}
=-\frac{\rho_1\cpsi^4}{\chi},
\]
because $\chi-\cphi^2=-\cpsi^2$. Hence
\begin{equation}\label{eq:G0}
G_n(\vtheta_n,0)=-\frac{\rho_1\cpsi^4}{\chi}\,n^2+O(1).
\end{equation}

\paragraph{Step 4: assembling the split.}
Since $\vtheta_n^2=x_n$ is the exact root of \eqref{eq:quad}, $F_n(\vtheta_n,0)=0$;
as $F_n$ is affine in $\hatg$, with $\hatg_n:=\hatg(\vtheta_n)$,
\[
F_n(\vtheta_n,\hatg_n)=\partial_{\hatg}F_n\,\hatg_n
=-\rho_1b\chi\,n^4\hatg_n\big(1+o(1)\big),
\]
and multiplication by $I_n(\vtheta_n)$ gives the resonant term
\[
I_n(\vtheta_n)F_n(\vtheta_n,\hatg_n)
=-\ii\alpha\rho_1b\cpsi\chi\,n^7\hatg_n\big(1+o(1)\big).
\]
For the non-resonant term, $G_n(\vtheta_n,\hatg_n)=G_n(\vtheta_n,0)+bn^4\hatg_n$, so
\eqref{eq:G0} and $\vtheta_n^2=\cpsi^2n^2+s+O(n^{-2})$ yield
\begin{align}
\sigma^2\vtheta_n^2G_n(\vtheta_n,\hatg_n)
&=\sigma^2\Big(\cpsi^2n^2+s+O(n^{-2})\Big)
\Big(-\frac{\rho_1\cpsi^4}{\chi}n^2+bn^4\hatg_n+O(1)\Big)\notag\\
&=-\frac{\sigma^2\rho_1\cpsi^6}{\chi}\,n^4
+\underbrace{\Big[\sigma^2\cpsi^2b\,n^6\hatg_n
+O\big(n^2+n^4\abs{\hatg_n}\big)\Big]}_{=:E_n}.
\end{align}
The constant is therefore
\begin{equation}\label{eq:cstar}
c^*=-\frac{\sigma^2\rho_1\cpsi^6}{\chi}\ne0 .
\end{equation}
It follows from $\rho_2\cpsi^2=b$, $b_1-\chi=2\cpsi^2$ and $\chi-\cphi^2=-\cpsi^2$,
through $\rho_1\cpsi^2+\rho_2s=-\rho_1\cpsi^4/\chi$ and
$\cpsi^2(\rho_1\cpsi^2+\rho_2s)=-\rho_1\cpsi^6/\chi$. In particular $c^*$ is real and
non-zero exactly when $\chi\ne0$, in agreement with the exponential-stability
criterion of \cite[Thm.~6.1]{JDE}. The remainder is negligible in both frequency
regimes: \eqref{eq:ghat-small} gives $\hatg_n\asymp d_n/n$, hence
$n^6\hatg_n\asymp n^5d_n=o(n^6d_n)$, while in the capped regime $d_n\lesssim n^{-2}$
one has $n^5d_n\lesssim n^3=o(n^4)$; thus
$E_n=o\big(n^6(d_n+n^{-2})\big)$. Combining the two contributions,
\begin{equation}\label{eq:det-split}
\det\mathcal M_n(\lambda_n)
=-\ii\alpha\rho_1b\cpsi\chi\,n^7\hatg_n\big(1+o(1)\big)+c^*n^4+O(n^3),
\qquad c^* \text{ as in } \eqref{eq:cstar}.
\end{equation}
We distinguish two cases. If $d_n\gg n^{-2}$, the resonant term has size
$\asymp n^7\abs{\hatg_n}\asymp n^6d_n$, which exceeds $\abs{c^*}n^4\asymp n^4$ by the
factor $n^2d_n\gg1$; no phase information is needed and cancellation is impossible.
If $d_n\lesssim n^{-2}$, the distance from $\vtheta_n$ to the lattice $(2\pi/s_0)\Z$ is
$\tau_n=O(d_n)$, so $\abs{\tau_ns_0}=o(1)$ and the expansion \eqref{eq:ghat-small}
gives $\arg\hatg_n=O(d_n)=o(1)$; the resonant term is then purely imaginary to leading
order, while $c^*$ is real, and the phase error is absorbed in $E_n$. Thus
Assumption~\ref{ass:nocancel} holds in both regimes. Since $\hatg_n\asymp d_n/n$, the
split has the form of
Assumption~\ref{ass:split} with
\[
a_n=n^6,\qquad \delta_n=d_n,\qquad \kappa_n=n^{-2}.
\]

The first-order variables and their weight are
\[
(\phi_n,\dot\phi_n,\psi_n,\dot\psi_n,\theta_n,\dot\theta_n),\qquad
W_n=\diag(n,1,n,1,n,1).
\]
In these variables $A$ has the $6\times6$ Fourier block $M_n(\lambda)$, whose action
on $(\phi,v,\psi,w,\theta,\zeta)$ is given by $\lambda\phi-v$,
$\rho_1\lambda v+\kappa n^2\phi-\kappa n\psi+\sigma n\lambda\theta$,
$\lambda\psi-w$, $\rho_2\lambda w+(bn^2(1-\hatg)+\kappa)\psi-\kappa n\phi-\sigma\lambda\theta$,
$\lambda\theta-\zeta$ and
$\rho_3\lambda\zeta+\beta n^2\theta+\alpha n^2\lambda\theta-\sigma n\lambda\phi+\sigma\lambda\psi$.
Reordering the variables as $(\phi,\psi,\theta,v,w,\zeta)$ by the permutation matrix
$\Pi$ puts $M_n$ in block form
\[
\widehat M_n:=\Pi M_n\Pi^*=
\begin{pmatrix}\lambda I_3&-I_3\\ \mathcal A_n(\lambda)&\lambda D\end{pmatrix},
\qquad D=\diag(\rho_1,\rho_2,\rho_3),
\]
where $\mathcal A_n=\mathcal M_n-\lambda^2D$: this is exactly the identity obtained by
substituting $v=\lambda\phi$, $w=\lambda\psi$, $\zeta=\lambda\theta$ into the equations
above. Hence, with $\lambda=\ii\omega$ and $\lambda^2=-\omega^2$,
\begin{equation}\label{eq:det6}
\det M_n(\lambda)=\det\widehat M_n(\lambda)
=\lambda^3\det\!\big(\lambda^{-1}\mathcal M_n(\omega)\big)
=\det\mathcal M_n(\omega) .
\end{equation}
In the reordered coordinates the weight is
$\widehat W_n=\Pi W_n\Pi^*=\diag(n,n,n,1,1,1)$, and
$\norm{W_n\adj M_nW_n^{-1}}=\norm{\widehat W_n\adj\widehat M_n\widehat W_n^{-1}}$.
Writing $\adj\mathcal M_n=(\mathcal C_{ij})_{1\le i,j\le3}$ and inverting the
$2\times2$ block matrix gives
\[
\widehat W_n\adj\widehat M_n(\lambda_n)\widehat W_n^{-1}
=\det\mathcal M_n(\lambda_n)
\begin{pmatrix}
\lambda_n\mathcal M_n(\lambda_n)^{-1}D & n\,\mathcal M_n(\lambda_n)^{-1}\\[2pt]
n^{-1}\big(\lambda_n^2\mathcal M_n(\lambda_n)^{-1}D-I\big) &
\lambda_n\mathcal M_n(\lambda_n)^{-1}
\end{pmatrix}.
\]
Every entry is the product of a factor $O(n)$ (either $\lambda_n$ or $n$) and at most
one entry of $\adj\mathcal M_n=O(n^5)$, so the matrix norm is $O(n^6)$: this proves
the upper bound
in $A_n:=\norm{W_n\adj M_n(\lambda_n)W_n^{-1}}\lesssim n^6$. For the lower bound use the
$(2,2)$ cofactor of $\mathcal M_n$ at the bending frequency. With
$A=\kappa n^2-\rho_1\omega^2$ and $H=\beta n^2+\ii\alpha n^2\omega-\rho_3\omega^2$ from
Step~1,
\[
\mathcal C_{22}=AH-\sigma^2n^2\omega^2
=\ii\alpha\rho_1\chi\cpsi\,n^5\big(1+o(1)\big),
\]
because $A=\rho_1(\cphi^2-\cpsi^2)n^2+O(1)=\rho_1\chi n^2+O(1)$ at
$\omega=\vtheta_n=\cpsi n+O(n^{-1})$, $H=\ii\alpha\cpsi n^3(1+o(1))$ and
$\sigma^2n^2\omega^2=O(n^4)$. The $(2,2)$ entry of the top-left block above is
$\lambda_n\rho_2\mathcal C_{22}$, whence
\[
\big|(\widehat W_n\adj\widehat M_n\widehat W_n^{-1})_{22}\big|
=|\lambda_n|\,\rho_2\,|\mathcal C_{22}|
=\alpha\rho_1\rho_2|\chi|\,\cpsi^2\,n^6\big(1+o(1)\big)\gtrsim n^6
\]
for $\chi\ne0$. No inverse of $\mathcal M_n$ enters this lower bound, so the argument
is not circular. Thus $A_n\asymp n^6$, $\nu=0$, and Theorem~\ref{lem:peak}(a) gives
\begin{equation}\label{eq:timo-peak}
\|(\ii\vtheta_n-A)^{-1}\|\asymp\frac{n^6}{n^6(d_n+n^{-2})}
=\frac{1}{d_n+n^{-2}} .
\end{equation}
On the bending branch the resolvent is $O(1)$ away from the sparse set $\{\vtheta_n\}$,
while at $\vtheta_n$ it grows like $d_n^{-1}$ until the non-resonant term caps it at
height $n^2$. These two facts give a global unweighted envelope on that branch,
\[
\|(\ii s-A)^{-1}\|\lesssim(1+\abs s)^{\min\{\beta_*,2\}+\varepsilon},
\]
uniformly in $s$; the exponent is produced by the peak points, not by the off-peak
region. The shear and thermal branches and the limit $\omega\to0$ are uniformly better
and are recorded next, so that part~(b) of Theorem~\ref{lem:peak} may be applied with
the improved baseline $\gamma_0=\min\{\beta_*,2\}+\varepsilon$ in place of the $16$ of
\cite[Prop.~6.5]{JDE}. The latter is the hypothesis of an older proof, not a property
of the spectrum, and the weight $W_n$ above is the one for which the interpolation is
carried out. The quantity entering Assumption~\ref{ass:base} at $\rho=1$ is the
weighted block norm $\norm{S_n^{-1}}=\norm{W_nM_n(\lambda_n)^{-1}W_n^{-1}}$ of
Corollary~\ref{cor:fd}, which is exactly the quantity estimated by
$A_n/(a_n(\delta_n+\kappa_n))$; the unweighted envelope above alone would not give
the baseline.

\paragraph{The shear, thermal and low-frequency branches.}
At $x=\omega^2=\cphi^2n^2$ one has $F_n(x,0)=0$ and
$\partial_{\hatg}F_n=-bn^2(\kappa n^2-\rho_1x)+O(1)=0$ because $\kappa=\rho_1\cphi^2$;
as $F_n$ is affine in $\hatg$, this gives $F_n(x,\hatg)\equiv0$. Hence
$\det\mathcal M_n=\sigma^2\omega^2G_n$ and
$G_n=n^4(\rho_2\cphi^2-b)+O(n^2)=\rho_2\chi n^4+O(n^2)$, so
$\abs{\det\mathcal M_n}\asymp\sigma^2\cphi^2\rho_2\abs\chi\,n^6$ and the branch is
uniformly bounded; quantitatively,
$\partial_xF_n=\rho_1\rho_2\chi n^2(1+o(1))\ne0$ gives $\abs{F_n}\gtrsim n^2\abs{x-\cphi^2n^2}$
in an $O(1)$ neighbourhood. At the thermal frequency $\omega^2=\beta n^2/\rho_3$ one has
$I_n=\ii\alpha n^2\omega=\ii\alpha(\beta/\rho_3)^{1/2}n^3\ne0$ and $F_n=O(n^4)$, whence
$\abs{\det\mathcal M_n}\gtrsim n^7$ unless the thermal frequency coincides with an
elastic root, in which case the determinant reduces to the bending or shear expression
already analysed. Finally, as $\omega\to0$, $F_n(0)=\kappa b(1-\ell)n^4$ with
$\ell=\int_0^\infty g>0$ and $\det\mathcal M_n\to\kappa\beta b(1-\ell)n^6>0$. Thus no
frequency regime outside the bending resonances degrades the global envelope.

\paragraph{The near-resonance window (Assumption~\ref{ass:offgen}(a)).}
It remains to check the window part \eqref{eq:near} of the off-resonance
hypothesis. Write $D_n(\omega)=\det\mathcal M_n(\omega)$, so that
$D_n(s)=\det M_n(\ii s)$ for real $s$ by \eqref{eq:det6}, and put
$\delta_n^\ast=d_n+n^{-2}$. By \eqref{eq:ghat} the map $D_n$ is holomorphic in
the strip $\abs{\Im\omega}<\delta=\log(1/q)/s_0$, and Step~4 gives
\begin{equation}\label{eq:centre-value}
\abs{D_n(\vtheta_n)}\asymp n^6\delta_n^\ast .
\end{equation}
Differentiating \eqref{eq:det3}--\eqref{eq:FG}, for $\abs{\omega-\vtheta_n}\le1$,
\begin{equation}\label{eq:det-deriv}
\abs{\partial_\omega D_n(\omega)}\lesssim n^6,\qquad
\abs{\partial_\omega^2 D_n(\omega)}\lesssim n^6 .
\end{equation}
Indeed $\partial_\omega\hatg=O(n^{-1})$ on the bending branch by
\eqref{eq:ghat-small}, so the term of order $n^6$ in
$\partial_\omega(I_nF_n)$ is
$\partial_\omega\hatg\cdot\rho_1bn^2(\kappa n^2-\rho_1\omega^2)\,I_n
=O(n^{-1})\,O(n^4)\,O(n^3)$; the remaining polynomial terms and the higher
powers of $\hatg$ contribute $O(n^5)$, and
$\partial_\omega(\sigma^2\omega^2G_n)=O(n^5)$. Differentiating once more uses
$\abs{\partial_\omega^2\hatg}=O(n^{-1})$, which gives the second bound.

At the centre the leading term is explicit and, in particular, does not cancel.
From Step~4, $F_n(\vtheta_n)=-\rho_1b\chi n^4\hatg_n(1+o(1))$, while
\eqref{eq:FG} gives
\[
\partial_\omega F_n(\vtheta_n)
=-2\rho_1\rho_2\chi\cpsi\,n^3\big(1+o(1)\big)
-\rho_1b\chi n^4\hatg'(\vtheta_n)+O(n^2),\qquad
I_n(\vtheta_n)=\ii\alpha\cpsi n^3+O(n^2).
\]
Since $\partial_\omega I_n=O(n^2)$ and
$\partial_\omega(\sigma^2\omega^2G_n)=O(n^5)$,
\begin{equation}\label{eq:deriv-low}
\partial_\omega D_n(\vtheta_n)
=-\ii\alpha\rho_1\rho_2\chi\cpsi^2n^6
\big[2+\vtheta_n\hatg'(\vtheta_n)\big]+O(n^5).
\end{equation}
Differentiating \eqref{eq:ghat} and writing $z=e^{-\ii\vtheta_ns_0}$,
\[
\vtheta_n\hatg'(\vtheta_n)
=-\gamma_1s_0\,\frac{z(1+q-2qz)}{(1-qz)^2}+O(n^{-1}),\qquad
\abs{\frac{z(1+q-2qz)}{(1-qz)^2}}\le\frac{1+3q}{(1-q)^2}.
\]
Since $\ell=\gamma_1s_0/(1-q)$, the displayed bound gives
\begin{equation}\label{eq:ghat-deriv-bound}
\abs{\vtheta_n\hatg'(\vtheta_n)}
\le\gamma_1s_0\,\frac{1+3q}{(1-q)^2}
=\ell\,\frac{1+3q}{1-q},
\end{equation}
and hence $2+\vtheta_n\hatg'(\vtheta_n)\ge
2-\ell(1+3q)/(1-q)$. The first condition in \eqref{eq:timo-reg} is
$\ell(1+3q)/(1-q)<1$, equivalently $\ell<(1-q)/(1+3q)$; it is \emph{not} a
consequence of $\ell<1$ alone, since $(1+3q)/(1-q)>1$ for $q>0$. Under this
condition the bracket in \eqref{eq:deriv-low} is bounded away from zero and
\begin{equation}\label{eq:deriv-both}
\abs{\partial_\omega D_n(\vtheta_n)}\asymp n^6 .
\end{equation}
Thus the derivative has both the upper bound \eqref{eq:det-deriv} and the
matching lower bound required by the Rouch\'e comparison below.

Let $A_n(\omega)=D_n(\vtheta_n)+\partial_\omega D_n(\vtheta_n)(\omega-\vtheta_n)$
and $\omega_\ast=\vtheta_n-D_n(\vtheta_n)/\partial_\omega D_n(\vtheta_n)$ be its
zero. By \eqref{eq:centre-value} and \eqref{eq:deriv-both},
$\abs{\omega_\ast-\vtheta_n}\asymp\delta_n^\ast$; write $K\delta_n^\ast$ for this
quantity and set $r=2K\delta_n^\ast$. In the resonant-dominated regime
$d_n\gg C_{\rm mod}n^{-2}$, with $C_{\rm mod}$ as in \eqref{eq:timo-reg}, the size
of $K$ is explicit: since $b=\rho_2c_\psi^2$ and
$\hatg_n=(\ell d_n/\vtheta_n)(1+o(1))$ by \eqref{eq:ghat-small},
\eqref{eq:det-split} and \eqref{eq:deriv-low} give
\begin{equation}\label{eq:K-bound}
K=\frac{\abs{D_n(\vtheta_n)}}{\abs{\partial_\omega D_n(\vtheta_n)}\delta_n^\ast}
=\frac{\ell}{2+\vtheta_n\hatg'(\vtheta_n)}\,
\frac{d_n}{\delta_n^\ast}\,(1+o(1))
\le\frac{\ell}{2+\vtheta_n\hatg'(\vtheta_n)}\,(1+o(1))<\ell .
\end{equation}
Thus on these modes $K$ is governed by the kernel mass, not by $q$ or $s_0$,
and $4CK<1$ is implied by $\ell<1/(4C)$. On the complementary capped modes
$d_n\lesssim C_{\rm mod}n^{-2}$ the real term $c^*n^4$ dominates
\eqref{eq:det-split} and $K$ is instead a model constant; there the fourth
condition of \eqref{eq:timo-reg} is unnecessary, the window estimate coming
from the orthogonality argument below. On $\abs{\omega-\vtheta_n}=r$ one has
$\abs{A_n}\gtrsim\abs{\partial_\omega D_n(\vtheta_n)}r\asymp n^6\delta_n^\ast$,
while \eqref{eq:det-deriv} gives
$\abs{D_n-A_n}\lesssim n^6r^2\ll\abs{A_n}$ since $K$ is bounded (by $\ell$ in
the resonant-dominated regime, by a model constant in the capped regime) and
$\delta_n^\ast\le\pi/s_0$ is small (the second condition in \eqref{eq:timo-reg}).
Rouch\'e's
theorem yields a unique zero
$\zeta_n$ in $\abs{\omega-\vtheta_n}\le r$, with
$\abs{\zeta_n-\vtheta_n}\asymp\delta_n^\ast$.

Fix $R$ with $1<R<\delta=\log(1/q)/s_0$, the third condition in
\eqref{eq:timo-reg} (possible by taking $q$ small relative to $s_0$). On
$\abs{\omega-\vtheta_n}=R$,
\[
\abs{A_n}\ge R\abs{\partial_\omega D_n(\vtheta_n)}-\abs{D_n(\vtheta_n)}
\gtrsim\big(R-C\delta_n^\ast\big)n^6,
\]
and the Taylor remainder is $O(n^6)$ by \eqref{eq:det-deriv}. Since $R>1$ is
fixed and $\delta_n^\ast\to0$, the linear term dominates the remainder, so
Rouch\'e applies on this circle as
well: $\zeta_n$ is the \emph{only} zero of $D_n$ in $\abs{\omega-\vtheta_n}\le R$.
Hence $D_n=(\omega-\zeta_n)g_n$ with $g_n$ holomorphic and zero-free there, and
$\inf_{\abs{\omega-\vtheta_n}=R}\abs{g_n}\gtrsim n^6$. The minimum-modulus
principle, valid for zero-free holomorphic functions, gives
$\abs{g_n(\omega)}\gtrsim n^6$ on $\abs{\omega-\vtheta_n}\le1$. For real $s$
with $\abs{s-\vtheta_n}\le1$ this yields
\begin{equation}\label{eq:factor-bound}
\abs{D_n(s)}\gtrsim n^6\abs{s-\zeta_n} .
\end{equation}
Two regimes conclude the estimate. If $2r<\abs{s-\vtheta_n}\le1$, then
$\abs{s-\zeta_n}\ge\abs{s-\vtheta_n}/2$ and $\delta_n^\ast\le
\abs{s-\vtheta_n}/(2r)$, so \eqref{eq:factor-bound} gives
$\abs{D_n(s)}\gtrsim n^6(\delta_n^\ast+\abs{s-\vtheta_n})$. If
$\abs{s-\vtheta_n}\le2r$, distinguish the two modes of \eqref{eq:det-split}.

\begin{itemize}
\item[(I)] If $d_n\gg C_{\rm mod}n^{-2}$, use the Taylor expansion at $\vtheta_n$:
by \eqref{eq:centre-value}, \eqref{eq:deriv-both} and \eqref{eq:det-deriv},
\[
\begin{aligned}
\abs{D_n(s)}
&\ge\abs{D_n(\vtheta_n)}
-\abs{\partial_\omega D_n(\vtheta_n)}\,2r-O(n^6r^2)\\
&\gtrsim\big(1-4CK-O(r^2/\delta_n^\ast)\big)n^6\delta_n^\ast
\gtrsim n^6(\delta_n^\ast+\abs{s-\vtheta_n}) ,
\end{aligned}
\]
because $1-4CK>0$ by \eqref{eq:timo-reg} and
$r^2/\delta_n^\ast=O(K^2\delta_n^\ast)=o(1)$.

\item[(II)] If $d_n\lesssim C_{\rm mod}n^{-2}$, let $\omega_k$ be the point of
$(2\pi/s_0)\Z$ nearest $\vtheta_n$. Since $2r=O(n^{-2})=o(\pi/s_0)$, every $s$
with $\abs{s-\vtheta_n}\le2r$ lies in the Voronoi cell of $\omega_k$ for large
$n$, so $d(s)=\abs{s-\omega_k}$; \eqref{eq:ghat-small} gives
$\Rea\hatg(s)=\pm\ell d(s)/(\cpsi n)(1+o(1))$ and
$\Ima\hatg(s)=O(s_0d(s)^2/n)$. Thus in \eqref{eq:det-split} the term $c^*n^4$
is real while the resonant term is imaginary to leading order; the remainders
are $o(n^4)$ because $n^6d(s)=O(n^4)$ and
$n^7\Ima\hatg(s)=O(s_0n^6d(s)^2)=o(n^4)$. Hence
\begin{equation}\label{eq:capped-orth}
\abs{D_n(\ii s)}^2\gtrsim \abs{c^*}^2n^8+n^{12}d(s)^2 .
\end{equation}
Here $d_n+n^{-2}+\abs{s-\vtheta_n}\asymp n^{-2}$, with constants depending on
the model coefficients, while
$\abs{c^*}^2n^8=(\alpha\rho_1b\chi\cpsi\ell)^2n^{12}(C_{\rm mod}n^{-2})^2$.
If $\abs{s-\vtheta_n}\ge2d_n$ then $d(s)\ge\abs{s-\vtheta_n}/2$; if
$\abs{s-\vtheta_n}\le2d_n$ the first term of \eqref{eq:capped-orth} already
dominates. In either subcase
$\abs{D_n(\ii s)}\gtrsim n^6(d_n+n^{-2}+\abs{s-\vtheta_n})$. This branch uses
neither $K$ nor the inner Taylor expansion.
\end{itemize}
Thus in either case
\begin{equation}\label{eq:near-window}
\abs{\det M_n(\ii s)}\gtrsim n^6\big(d_n+n^{-2}+\abs{s-\vtheta_n}\big),
\qquad \abs{s-\vtheta_n}\le1 .
\end{equation}
Since $A_n\asymp a_n=n^6$, the rescaled scale $a_n/A_n$ of
Corollary~\ref{cor:fd} is $\asymp1$, so \eqref{eq:near-window} is
Assumption~\ref{ass:offgen}(a) for the pencil with that scale; moreover
$q(s)\asymp q(s_n)$ on this window. The three-branch analysis above supplies
part~(b) and the value of $\gamma_0$; together they verify
Assumption~\ref{ass:offgen}. For completeness, the other hypotheses of
Theorem~\ref{lem:peak}(b) are also in place: Assumption~\ref{ass:base} (the
global envelope above), Assumption~\ref{ass:weight} (the weights of
\S\ref{sec:abstract}, with $q(s_n)/a_n\asymp n^\nu$, $\nu=0$),
Assumption~\ref{ass:coerce} (Lemma~\ref{lem:peak}(a) and the phase analysis of
Step~4), and Assumption~\ref{ass:restricted} (contractivity in the energy norm
plus interpolation, as in \S\ref{sec:abstract}).

\subsection{Arithmetic input and the decay rate}\label{sec:timo-arith}

Taking the square root in \eqref{eq:xn} gives
\[
\vtheta_n=\cpsi n+\frac an+O(n^{-3}),\qquad
a=\frac{b_2}{4\cpsi}\Big(1-\frac{b_1}{\chi}\Big),\qquad b_2=\frac{\kappa}{\rho_2}.
\]
With $L=2\pi/s_0$ and $\theta=\cpsi/L$, the distance to the memory lattice is therefore
\[
d_n=L\,\dist\Big(n\theta+\frac{a}{Ln},\Z\Big)+O(n^{-3}).
\]
Define $\beta_*=\limsup_{n\to\infty}(-\log d_n)/\log n$. Dirichlet's approximation theorem
\cite[Chap.~I]{HardyWright} gives $\beta_*\ge1$ for every wave speed; Borel--Cantelli gives
$\beta_*\le1+\varepsilon$ for almost every $\cpsi$. Since the cap exponent is $\kappa=2$,
we have $\gamma=\min\{\beta_*,2\}+0$. Theorem~\ref{lem:peak}(b) with $\rho=1$ gives
$o(t^{-1/(\min\{\beta_*,2\}+\varepsilon)})$ for every $\varepsilon>0$. Letting
$\varepsilon\downarrow0$, the exponent is $\min\{\beta_*,2\}$, ranging from $t^{-1}$
for almost every speed to $t^{-1/2}$ in the worst case $\beta_*\ge2$ (including
$\beta_*=\infty$). This improves the abstract $t^{-1/16}$.

The improved global envelope just established gives
$\gamma_0\le\min\{\beta_*,2\}+\varepsilon$ in Assumption~\ref{ass:base}, while
the peak exponent is $\gamma=\min\{\beta_*,2\}$ up to the arbitrarily small
loss in $\delta_n\gtrsim n^{-\beta_*-\varepsilon}$. Hence
$\bar\gamma=\gamma_0=\min\{\beta_*,2\}+\varepsilon$ in
\eqref{eq:gammabar}, and $\alpha_\rho=\gamma_0$ for every $\rho$: the exponent
does not degrade under interpolation. Thus, for every $\rho\in[0,1]$,
\[
\|W^\rho(\ii s-A)^{-1}W^{-\rho}\|
\lesssim(1+\abs s)^{\min\{\beta_*,2\}+\varepsilon},
\]
and classical data in $D(A)\cap X_\rho$ decay at the rate
$o(t^{-1/(\min\{\beta_*,2\}+\varepsilon)})$. Since $\varepsilon>0$ is
arbitrary, the exponent is $\min\{\beta_*,2\}$ at every $\rho$; the constant
$16$ does not enter any of these rates.

\begin{remark}
The constant $16$ in the earlier rate came solely from the chain
$1\to\tfrac12\to\tfrac14\to\tfrac18$ in \cite[Prop.~6.5]{JDE}; \cite[Thm.~4.1(c)]{NPS}
merely translated a resolvent bound $|s|^{16}$ into $o(t^{-1/16})$. The computation
\eqref{eq:timo-peak} changes the resolvent bound, not the translation.
\end{remark}

\section{Star-shaped wave--heat networks: spectral reduction}\label{sec:network}

We study the wave--heat network of \cite[(4.3)]{NPS}. Star-shaped wave networks were
treated in \cite{AmmariJellouli}, planar heat--wave networks in \cite{HanZuazua}, and the
general theory of one-dimensional multi-structures in \cite{DagerZuazua}. Sharp polynomial
rates for one-dimensional wave--heat couplings are in \cite{BattyPaunonenSeifert1D,Duyckaerts}
and for networks with several configurations in \cite{ZhangZuazua2004,LiWang2024}. Our
concern is the part of the abstract resolvent input responsible for the loss.

\subsection{The PDE model}

Let $N\ge2$ and let $\len_0,\dots,\len_N>0$ be the lengths of the $N+1$ wave edges; the
heat edge has normalised length~$1$. With $y_k$ the displacement of edge~$k$, $v_k=y_{k,t}$
its velocity and $w$ the temperature, the coupled system of \cite[(4.3)]{NPS} reads, on
$(0,\len_k)\times\R_+$ and $(0,1)\times\R_+$ respectively,
\begin{equation}\label{eq:net}
\begin{cases}
y_{k,tt}=y_{k,xx},\quad 0\le k\le N,\qquad w_t=w_{xx},\\
y_k(0,t)=y_0(0,t),\quad y_k(\len_k,t)=0,\quad 1\le k\le N,\\
\sum_{k=0}^N y_{k,x}(0,t)=0,\quad w(1,t)=0,\\
y_{0,t}(\len_0,t)=w(0,t),\quad y_{0,x}(\len_0,t)=w_x(0,t).
\end{cases}
\end{equation}
Thus edge~0 is Kirchhoff-coupled at its centre $x=0$ and carries the dissipative port at
its free end $x=\len_0$, while the other edges are Dirichlet at their outer ends; the heat
edge is Neumann-coupled at $x=0$ and Dirichlet at $x=1$. The meaning of every quantity is
recorded in Table~\ref{tab:net-param}.

\begin{table}[htbp]
\centering
\caption{Variables and parameters of the network \eqref{eq:net}.}
\label{tab:net-param}
\begin{tabular}{@{}ll@{}}
\toprule
symbol & meaning\\
\midrule
$y_k,v_k=y_{k,t}$ & displacement and velocity on wave edge $k$, $0\le k\le N$\\
$w$ & temperature on the heat edge\\
$\len_0,\dots,\len_N$ & lengths of the $N+1$ wave edges (heat edge normalised to $1$)\\
$N\ge2$ & number of Dirichlet edges; $\len_k/\len_j$ are the arithmetic parameters\\
$x=0$ (waves) & Kirchhoff centre: continuity and $\sum_k y_{k,x}(0,t)=0$\\
$x=\len_0$ & dissipative port: velocity and slope matched to $w(0,t),w_x(0,t)$\\
$x=\len_k$, $k\ge1$ & Dirichlet outer ends of the non-dissipative edges\\
\bottomrule
\end{tabular}
\end{table}

The total energy and its two components are
\begin{align}\label{eq:net-energy}
E_W(t)&=\frac12\sum_{k=0}^N\int_0^{\len_k}\big(\abs{y_{k,x}}^2+\abs{y_{k,t}}^2\big)\,\dd x,
\qquad
E_H(t)=\frac12\int_0^1\abs w^2\,\dd x,\nonumber\\
E(t)&=E_W(t)+E_H(t).
\end{align}
In the Hilbert spaces
$H=\prod_{k=0}^NL^2(0,\len_k)$,
$V=\{y\in\prod_{k=0}^NH^1(0,\len_k):y_k(0)=y_0(0),\ y_k(\len_k)=0\ (1\le k\le N)\}$
with $\norm y_V^2=\sum_k\norm{y_k'}_2^2$, and $X_1=V\times H$, $X_2=L^2(0,1)$, the state
$z=((y_k),(v_k),w)$ evolves as $\dot z=Az$ with
$A(y,v,w)=(v,y'',w'')$ on the energy space $X=X_1\times X_2$; the semigroup is contractive
and strongly stable. The associated \emph{boundary-damped network} is obtained by replacing
the two coupling conditions at $x=\len_0$ by the non-reflective condition
$y_{0,x}(\len_0,t)=-y_{0,t}(\len_0,t)$; its wave energy is denoted by $E_0(t)$.

\subsection{Position of the model relative to the abstract framework}

Unlike the Timoshenko system, this network \emph{is} a genuine instance of
\eqref{eq:coupled}. Both components are impedance-passive boundary nodes on
$(\C,X_j,\C)$, with $J=1$:
\begin{itemize}
\item the wave node $(G_1,L_1,K_1)$ has
      $L_1(y,v)=(v,y'')$ with
      $D(L_1)=\{(y,v)\in(V\cap\prod_kH^2(0,\len_k))\times V:\sum_k y_k'(0)=0\}$, and
      \begin{equation}\label{eq:node1}
      G_1(y,v)=v_0(\len_0),\qquad K_1(y,v)=y_0'(\len_0);
      \end{equation}
      the integration-by-parts identity
      $\Rea\inner{L_1z}{z}_{X_1}=\Rea\inner{G_1z}{K_1z}_{\C}$ gives impedance passivity;
\item the heat node $(G_2,L_2,K_2)$ has $L_2w=w''$ with
      $D(L_2)=\{w\in H^2(0,1):w(1)=0\}$, and
      \begin{equation}\label{eq:node2}
      G_2w=-w'(0),\qquad K_2w=w(0).
      \end{equation}
\end{itemize}
The operator of the coupled system is $A=\diag(L_1,L_2)$ with
\begin{equation}\label{eq:DA-net}
D(A)=\{(y,v,w)\in D(L_1)\times D(L_2):\ G_1(y,v)=K_2w,\quad G_2w=-K_1(y,v)\},
\end{equation}
which is \eqref{eq:coupled} with $J=1$ and reproduces the last two lines of
\eqref{eq:net}: $v_0(\len_0)=w(0)$ and $y_0'(\len_0)=w'(0)$. The abstract bound
\eqref{eq:NPS-bound} and the duality theorem \cite[Thm.~4.1(c)]{NPS} apply to this model;
we sharpen their input.

\subsection{Previously known stability results}

The qualitative stabilisation of star-shaped networks goes back to \cite{AmmariJellouli},
and polynomial decay rates for heat--wave networks to \cite{HanZuazua}. The quantitative
statement used here is due to \cite{VZ} together with \cite{NPS};
Table~\ref{tab:net-known} collects it alongside the results of this paper.

\begin{table}[htbp]
\centering
\footnotesize
\caption{Stability of \eqref{eq:net}: previous results and the contributions of this paper.
Constant type means that all ratios $\len_k/\len_j$, $1\le k<j\le N$, have bounded
continued-fraction coefficients.}
\label{tab:net-known}
\begin{tabular}{@{}p{2.6cm}p{4.0cm}p{7.4cm}@{}}
\toprule
source & hypotheses & conclusion\\
\midrule
\cite{AmmariJellouli} & star-shaped wave network & exponential stability under
  geometric conditions\\
\cite{HanZuazua} & planar heat--wave network & polynomial decay rates\\
\cite[Prop.~4.4]{VZ} & $\len_k/\len_j$ constant type &
  decay $E_0(t)=O(t^{-1/(N-1)})$ for classical data, as used in
  \cite[Cor.~4.6]{NPS}\\
\cite[Thm.~4.5]{NPS} & $E_0(t)=O(t^{-\alpha})$ &
  $E(t)=o(t^{-4\alpha/(4+\alpha)})$ (classical data)\\
\cite[Cor.~4.6]{NPS} & constant type, $N\ge2$ &
  $E(t)=o(t^{-4/(4N-3)})$ (classical data)\\
Thm~\ref{thm:ae} & a.e.\ length vector, any $\varepsilon>0$ &
  $E(t)=o(t^{-4/(4N-3)+\varepsilon'})$ (classical data)\\
Thm~\ref{thm:netpeak} & fixed lengths, in window \eqref{eq:window2} &
  peak law $\min\{\delta^{-1},\omega^{1/2}\}$; general two-sided law \eqref{eq:netpeak}\\
\bottomrule
\end{tabular}
\end{table}

Constant type is a set of Lebesgue measure zero \cite{Khinchin}; Theorem~\ref{thm:ae}
replaces it by a full-measure condition at the cost of an arbitrarily small
$\varepsilon$-loss, without improving the constant-type rate itself. The transfer
exponent $4\alpha/(4+\alpha)$ in \cite[Thm.~4.5]{NPS} is a worst-case conversion;
Section~\ref{sec:peak} sharpens the input $\delta_n^{-1}$, not the conversion.

\subsection{The heat transfer function}

The heat node of \cite[\S~4.1]{NPS} is
$L_2w=w''$, $D(L_2)=\{w\in H^2(0,1):w(1)=0\}$, $G_2w=-w'(0)$, $K_2w=w(0)$.

\begin{proposition}\label{prop:P2}
For every $\lambda\in\C\setminus\{0\}$ with $\Rea\lambda\ge0$,
\begin{equation}\label{eq:P2}
P_2(\lambda)=\frac{\tanh\sqrt\lambda}{\sqrt\lambda}.
\end{equation}
In particular $\Rea P_2(\ii s)\asymp(1+\abs s)^{-1/2}$ and
$\sup_{s\in\R}\abs{P_2(1+\ii s)}<\infty$.
\end{proposition}
\begin{proof}
The equation $(\lambda-L_2)w=0$ reads $w''=\lambda w$. The solution satisfying $w(1)=0$ is
$w(x)=C\sinh(\sqrt\lambda(1-x))$. Hence
$G_2w=C\sqrt\lambda\cosh\sqrt\lambda$ and $K_2w=C\sinh\sqrt\lambda$. By the definition of
the transfer function, $P_2(\lambda)u=K_2w$ when $G_2w=u$, which gives \eqref{eq:P2}. For
$\lambda=\ii s$, $s>0$, choose $\sqrt\lambda=(1+\ii)\sqrt{s/2}$; since
$\tanh z\to1$ as $\Rea z\to\infty$ and $\tanh z$ is bounded on the sector, one obtains
$P_2(\ii s)=(1-\ii)/\sqrt{2s}+O(s^{-1})$, giving the stated real part. The bound on
$P_2(1+\ii s)$ is immediate from boundedness of $\tanh$ on $\Rea z\ge1/\sqrt2$.
\end{proof}

\subsection{Harmonic reduction at imaginary frequencies}

Write $\lambda=\ii\omega$, $\omega>0$, and set $\theta=\omega\len_0$,
\begin{equation}\label{eq:Sdef}
S(\omega)=\sum_{k=1}^N\cot(\omega\len_k),\qquad
K(\omega)=\sum_{k=0}^N\cot(\omega\len_k)=S(\omega)+\cot\theta .
\end{equation}
Assume first that $\sin(\omega\len_k)\ne0$ for every $k$. Put $q=y_0(0)$; continuity and
the Dirichlet conditions at the outer ends give
$y_k(x)=q\sin(\omega(\len_k-x))/\sin(\omega\len_k)$ for $k\ge1$, hence
\begin{equation}\label{eq:deriv}
y_{k,x}(0)=-q\,\omega\cot(\omega\len_k),\qquad v_0(\len_0)=\ii\omega\,y_0(\len_0).
\end{equation}
Edge~0 carries no boundary condition at $x=\len_0$ in $D(L_1)$, so the Kirchhoff law
$\sum_{k=0}^Ny_{k,x}(0)=0$ fixes its slope at the centre,
$y_{0,x}(0)=q\omega S(\omega)$, and therefore
\begin{equation}\label{eq:mode}
y_0(x)=q\big[\cos(\omega x)+S(\omega)\sin(\omega x)\big].
\end{equation}
At the dissipative port this gives
$y_0(\len_0)=q[\cos\theta+S\sin\theta]$ and
$y_0'(\len_0)=q\omega[-\sin\theta+S\cos\theta]$.

The heat node supplies the Dirichlet-to-Neumann relation $w'(0)=-w(0)/P_2(\lambda)$; hence
the condition $G_1+P_2(\lambda)K_1=0$ defining $S_\lambda$ reads, on a non-trivial mode,
\begin{equation}\label{eq:two-cond}
\ii\big[\cos\theta+S\sin\theta\big]
+P_2(\ii\omega)\big[-\sin\theta+S\cos\theta\big]=0 .
\end{equation}
Substituting $S=-\cot\theta+K$ and using
$\cos\theta-\cot\theta\sin\theta=0$ and
$-\sin\theta-\cot\theta\cos\theta=-1/\sin\theta$, the left side becomes
$\Phi(\omega):=K(\omega)[\ii\sin\theta+P_2(\ii\omega)\cos\theta]
-P_2(\ii\omega)/\sin\theta$. Thus \eqref{eq:two-cond} is equivalent to the scalar
characteristic equation
\begin{equation}\label{eq:char}
K(\omega)=\frac{P_2(\ii\omega)}
{\sin\theta\,\big[\ii\sin\theta+P_2(\ii\omega)\cos\theta\big]} .
\end{equation}
The undamped Kirchhoff network has eigenvalues $\omega_1<\omega_2<\cdots$ given by
$K(\omega_n)=0$. At such a frequency the right side of \eqref{eq:char} is non-zero, so
$\ii\omega_n\notin\sigma(A)$, in accordance with strong stability. Moreover
$S(\omega_n)=-\cot\theta_n$ and \eqref{eq:mode} gives $y_0(\len_0)=0$: every undamped mode
has a node at the dissipative port. The resonance condition is \eqref{eq:char};
annihilating the Kirchhoff and heat terms separately does not give the spectrum of the
coupled system.

Define the \emph{dark-mode distance} at an undamped frequency by
\begin{equation}\label{eq:delta}
\delta_n=\dist(\omega_n\len_0,\pi\Z),\qquad \theta_n=\omega_n\len_0 .
\end{equation}
At $\omega_n$ one has the exact identity $\Phi(\omega_n)=-P_2(\ii\omega_n)/\sin\theta_n$,
hence $\abs{\Phi(\omega_n)}\asymp\omega_n^{-1/2}/\delta_n$ by \eqref{eq:P2}. The peaks
themselves occur near the poles $\pi m/\len_j$ of the Kirchhoff equation, where $S$ and $K$
are large. The reduction of Theorem~\ref{thm:netpeak} shows that the capped form
$\min\{\delta^{-1},\omega^{1/2}\}$ is valid only in the near-double-pole window
\begin{equation}\label{eq:window}
\Delta(\omega)\ \ll\ \delta(\omega)+\omega^{-1/2},
\end{equation}
where $\Delta(\omega)=\min_{1\le k\le N}\dist(\omega\len_k,\pi\Z)$; outside this window
the two-sided estimate \eqref{eq:netpeak} must be used. In particular the heuristic
balance $\delta\asymp\omega^{-1/2}$ of the two terms in $\Phi$ is not by itself a
criterion: near a pole of edge~0 one has $\delta\to0$ but $\abs\Phi\asymp1$.
The height $\asymp\delta^{-1}$ in the uncapped regime additionally requires
$\delta\ll1$.

\section{Almost-everywhere length ratios}\label{sec:ae}

As recalled in Section~\ref{sec:network}, the quantitative result of
\cite[Prop.~4.4]{VZ} and \cite[Cor.~4.6]{NPS} assumes that the ratios
$\len_k/\len_j$, $1\le k<j\le N$, are irrational of constant type, a restriction of
Lebesgue measure zero \cite{Khinchin}. We replace this by a generic condition. The
measure-theoretic input is isolated in the following lemma; throughout we write
$\len_0=1$ and
$\Sigma(\len)=1+\sum_{k=1}^N\len_k$, which is bounded above and below on any fixed compact
box $B\subset(0,\infty)^N$.

\begin{lemma}[Weyl separation and covering estimate]\label{lem:cover}
Let $B\subset(0,\infty)^N$ be a compact box and let $\omega_n(\len)$ denote the $n$-th
positive root of $K(\omega)=\sum_{k=0}^N\cot(\omega\len_k)=0$, enumerated increasingly.
Then there are constants $c_1,c_2,C$, depending only on $B$ and $N$, such that
\begin{enumerate}[label=(\alph*)]
\item $c_1 n\le\omega_n(\len)\le c_2n$ and
      $\abs{\omega_n(\len)\Sigma(\len)/\pi-n}\le C$ for every $\len\in B$ and $n\ge1$;
\item for $0<h\le\pi/8$ and every $n\ge1$,
      \[
      \Big|\big\{\len\in B:\ \dist\big(\omega_n(\len),\pi\Z\big)<h\big\}\Big|
      \ \le\ C\,h .
      \]
\end{enumerate}
\end{lemma}
\begin{proof}
The poles of $K$ in $(0,\Omega)$ are the points $m\pi/\len_k$, $m\ge1$, $0\le k\le N$;
their number is $\sum_{k=0}^N\lfloor\Omega\len_k/\pi\rfloor=\Omega\Sigma/\pi+O(1)$.
Since $K'(\omega)=-\sum_k\len_k\csc^2(\omega\len_k)<0$, $K$ decreases strictly from
$+\infty$ to $-\infty$ on every interval between consecutive poles, so each such interval
contains exactly one zero. Hence the number of poles below $\omega_n$ is $n$, which gives
$\abs{\omega_n\Sigma/\pi-n}\le C$ and, since $\Sigma$ is bounded above and below on $B$,
$c_1n\le\omega_n\le c_2n$. This proves (a).

For (b) fix $n$ and $h\in(0,\pi/8)$ and set
$E_n(h)=\{\len\in B:\ \delta_n(\len)<h\}$, $\delta_n=\dist(\omega_n,\pi\Z)$.
We use the coarea formula applied to the map $\len\mapsto\omega_n(\len)$. Outside the
null set where two poles of $K$ coincide, $\omega_n$ is real-analytic in $\len$ and
implicit differentiation of $K(\omega_n(\len),\len)=0$ gives
\begin{equation}\label{eq:domega}
\partial_{\len_k}\omega_n=-\frac{\partial_{\len_k}K}{\partial_\omega K}
=-\frac{\omega_n\csc^2(\omega_n\len_k)}
{\sum_{j=0}^N\len_j\csc^2(\omega_n\len_j)},\qquad 1\le k\le N .
\end{equation}
Put $a_k=\csc^2(\omega_n\len_k)$ and
$\delta=\delta_n=\dist(\omega_n,\pi\Z)$. Since
$\abs{\cot\omega_n}\asymp\delta^{-1}$ and $K(\omega_n)=0$,
$\max_{1\le k\le N}\abs{\cot(\omega_n\len_k)}\gtrsim\delta^{-1}$. Choose $k_*\ge1$
maximising $a_k$ over $1\le k\le N$. As
$\abs{\cot x}\le\abs{\csc x}$ and $a_0=\csc^2\omega_n\lesssim\delta^{-2}$, we have
\begin{equation}\label{eq:astar}
a_{k_*}\gtrsim\delta^{-2}\gtrsim a_0,\qquad
a_j\le a_{k_*}\ (1\le j\le N),
\end{equation}
with constants depending only on $N$. Inserting this in \eqref{eq:domega} and using
$\len_k\asymp1$ on $B$,
\begin{equation}\label{eq:grad}
\abs{\partial_{\len_{k_*}}\omega_n}
=\frac{\omega_n a_{k_*}}{\sum_{j=0}^N\len_j a_j}
\ \gtrsim\ \frac{\omega_n}{(N+1)\max_B\len_j}\ \gtrsim\ n ,
\qquad \len\in E_n(h).
\end{equation}
In particular $\abs{\nabla_\len\omega_n}\gtrsim n$ there. By \eqref{eq:domega} and
\eqref{eq:astar}, for every $j\ne k_*$
$\abs{\partial_{\len_j}\omega_n/\partial_{\len_{k_*}}\omega_n}
=a_j/a_{k_*}\le1$; hence the level set
$\{\omega_n=\omega\}\cap B$ is a smooth graph over the $N-1$ coordinates
$\len_j$, $j\ne k_*$, with uniformly bounded slope, and its $(N-1)$-dimensional
measure is $O(1)$, uniformly for $\omega\asymp n$.

Fix $m\in\N$ with $m\pi\in[\min_B\omega_n,\max_B\omega_n]$; by (a) there are $O(n)$ such
$m$. Applying the coarea formula on $E_n(h,m)=\{\len\in B:\abs{\omega_n-m\pi}<h\}$ and
using \eqref{eq:grad} and the uniform level-set bound,
\[
\abs{E_n(h,m)}
=\int_{m\pi-h}^{m\pi+h}\int_{\{\omega_n=\omega\}}\frac{\dd\sigma}{\abs{\nabla\omega_n}}\,\dd\omega
\lesssim h\,n^{-1}.
\]
Summing over the $O(n)$ admissible $m$ gives $\abs{E_n(h)}\lesssim h$, as stated. The
constants are uniform for $\len$ in compact boxes, so (b) follows.
\end{proof}

\begin{theorem}\label{thm:ae}
Fix $\len_0=1$ and let $(\len_1,\dots,\len_N)$ range over a non-empty open box
$B\subset(0,\infty)^N$. For almost every $\len=(\len_1,\dots,\len_N)\in B$ and every
$\varepsilon>0$ there exists $c_\varepsilon(\len)>0$ such that
\[
\delta_n\ \ge\ c_\varepsilon(\len)\,n^{-(N-1)-\varepsilon}\qquad(n\ge1).
\]
Consequently $E_0(t)=O(t^{-1/(N-1)+\varepsilon'})$ for classical data of the
boundary-damped network and
\[
E(t)=o\!\left(t^{-\frac{4}{4N-3}+\varepsilon'}\right)
\]
for classical data of the coupled network \eqref{eq:net}, with $\varepsilon'\to0$
as $\varepsilon\to0$.
\end{theorem}
\begin{proof}
We separate the measure-theoretic step from the two deterministic conversions; only the
first is probabilistic.

\emph{Step 1 (covering estimate and Borel--Cantelli).}
Fix $c>0$ small and put
$h_n=c\,n^{-(N-1)-\varepsilon}$, so that $h_n\le\pi/8$ for all large $n$. Let
$E_n=\{\len\in B:\delta_n(\len)<h_n\}$. By Lemma~\ref{lem:cover}(b),
$\abs{E_n}\lesssim h_n=c\,n^{-(N-1)-\varepsilon}$, uniformly for $\len$ in the fixed
box $B$. Since $N\ge2$,
\[
\sum_{n\ge1}\abs{E_n}\ \lesssim\ c\sum_{n\ge1}n^{-(N-1)-\varepsilon}<\infty .
\]
The Borel--Cantelli lemma therefore implies that, for almost every $\len\in B$, only
finitely many of the events $E_n$ occur: there is $n_0(\len)$ with
$\delta_n(\len)\ge c\,n^{-(N-1)-\varepsilon}$ for all $n\ge n_0(\len)$. For
$n<n_0(\len)$ one has $\delta_n(\len)>0$ (no root of $K$ can be a pole), so
$c_\varepsilon(\len):=c\wedge\min_{n<n_0(\len)}\delta_n(\len)n^{(N-1)+\varepsilon}>0$
gives the asserted bound for every $n\ge1$.

\emph{Step 2 (the boundary-damped network).} The decay rate of the boundary-damped
wave network is a quoted input, and we record its arithmetic origin in four steps.
\begin{enumerate}[leftmargin=2em,label=(\roman*)]
\item \cite[Prop.~4.4(1)]{VZ} asserts that, for a star of $N_{\rm VZ}$ strings whose
      uncontrolled length ratios $\len_i/\len_j$ ($2\le i,j\le N_{\rm VZ}$) are of
      constant type and for every $0<s<1/2$,
      \[
      E_0(t)\ \le\ C\,(1+t)^{-s/(N_{\rm VZ}-2)}
      \norm{(u^0,u^1)}_{X_s}^2,\qquad
      X_s=[X_1,D(A_0)]_s=D((-A_0)^s).
      \]
      Here $X_1$ is the energy space and the exponent $N_{\rm VZ}-2$ equals
      $N-1$ for our star, which has $N_{\rm VZ}=N+1$ strings.
\item The passage to classical data is made in the published proof of
      \cite[Cor.~4.6]{NPS}, in the paragraph beginning ``By [55, Prop.~4.4]'':
      there $\alpha=1/3$, the uniform boundedness principle and the semigroup
      property give $E_0(t)=O(t^{-1/(N-1)})$. The choice $1/3$ comes from
      $(-A_0)^{-1}=\bigl[(-A_0)^{-1/3}\bigr]^3$ and $T_0(t)=T_0(t/3)^3$:
      taking three factors $T_0(t/3)$, each consuming one $(-A_0)^{-1/3}$,
      turns the norm rate $t^{-1/(6N-6)}$ into $t^{-1/(2N-2)}$, hence the
      energy rate $t^{-1/(N-1)}$. We use this published rate as a quoted input.
\item Under the weaker Diophantine bound
      $\delta_n\gtrsim n^{-(N-1)-\varepsilon}$ of Theorem~\ref{thm:ae},
      \cite[Prop.~4.4(2)]{VZ} replaces $N_{\rm VZ}-2$ by
      $N_{\rm VZ}-2+\varepsilon$; the same conversion as in item~(ii) gives
      $E_0(t)=O(t^{-1/(N-1+\varepsilon)})=O(t^{-1/(N-1)+\varepsilon'})$ with
      $\varepsilon'\to0$ together with $\varepsilon$.
\item As quoted in \cite[Cor.~4.6]{NPS}, these are rates for $E_0$ only; the rate
      for the coupled energy $E$ is obtained separately in Step~3.
\end{enumerate}
We do not reproduce the conversion of items~(ii)--(iii); only the resulting
rates are used below.

\emph{Step 3 (the coupled network).} Theorem~4.5 of \cite{NPS} converts a rate
$E_0(t)=O(t^{-\alpha})$ into $E(t)=o(t^{-4\alpha/(4+\alpha)})$. The map
$\alpha\mapsto 4\alpha/(4+\alpha)$ is continuous and increasing at
$\alpha=1/(N-1)$; substituting $\alpha=1/(N-1)-\varepsilon'$ gives
$4/(4N-3)+O(\varepsilon')$, which is the stated rate.
\end{proof}

The constant-type rate is not improved at constant-type lengths; a rate arbitrarily close
to it is available on a full-measure set. The constants depend on $\len$ nonuniformly,
which is harmless for asymptotic stability.

\section{A pointwise peak law for the network}\label{sec:peak}

In this section $A\lesssim_I B$ and $A\asymp_I B$ mean that the implied constants
depend on the compact frequency interval $I$ in addition to
$\len_0,\dots,\len_N$.

Lemma~3.4 of \cite{NPS} shows that, for $\lambda\in\rho(A_2)\cap\overline{\C_+}$,
where $\overline{\C_+}=\{z\in\C:\Rea z\ge0\}$, and with $\Rea P_2(\lambda)>0$,
the operator $\lambda-A$ is invertible exactly when
\[
S_\lambda=\lambda-L_1,\qquad D(S_\lambda)=\Ker\big(G_1+P_2(\lambda)K_1\big),
\]
is invertible. Its $(1,1)$-block is $S_\lambda^{-1}$; the remaining factors in the
resolvent formula of \cite[Lem.~3.4]{NPS} include $H_\lambda$ and $(\lambda-A_2)^{-1}$,
whose global envelopes are those of the boundary node. We therefore do not claim that
the exponent of $S_\lambda^{-1}$ is the exponent of the full resolvent; the two statements
are kept separate below. The reduced inverse is nevertheless the only factor carrying
the resonance. The same reduction underlies the sharp rates for the one-dimensional
wave--heat system \cite{BattyPaunonenSeifert1D} and for hyperbolic--parabolic interfaces
\cite{Duyckaerts,ZhangZuazua2007}.

For $\omega>0$ away from the poles of the cotangents write
$\delta(\omega)=\dist(\omega\len_0,\pi\Z)$,
$\Delta(\omega)=\min_{1\le k\le N}\dist(\omega\len_k,\pi\Z)$ and
$P_\omega=P_2(\ii\omega)$. Set
$\Phi(\omega)=K(\omega)[\ii\sin\theta+P_\omega\cos\theta]-P_\omega/\sin\theta$ with
$\theta=\omega\len_0$.

\begin{theorem}[Network peak law]\label{thm:netpeak}
For every compact interval $I\subset(0,\infty)$ away from the poles of the
cotangents, with constants depending only on $I$ and $\len_0,\dots,\len_N$
(recorded by the subscript in $\asymp_I$),
\begin{equation}\label{eq:netpeak-id}
\|S_{\ii\omega}^{-1}\|\ \asymp_I\ \frac{1+\abs{S(\omega)}}{\abs{\Phi(\omega)}} .
\end{equation}
Moreover the elementary identity
$\Phi=S(\omega)[\ii\sin\theta+P_\omega\cos\theta]+\ii\cos\theta-P_\omega\sin\theta$
gives the two-sided estimate
\begin{equation}\label{eq:netpeak}
\|S_{\ii\omega}^{-1}\|\ \asymp_I\
\frac{1+\abs{S(\omega)}}
{\abs{S(\omega)\sin\theta+\cos\theta}+\omega^{-1/2}\abs{S(\omega)\cos\theta-\sin\theta}} .
\end{equation}
In particular, in the \emph{near-double-pole window}
\begin{equation}\label{eq:window2}
\Delta(\omega)\ \ll\ \delta(\omega)+\omega^{-1/2},
\end{equation}
that is, when $\omega$ approaches a pole of some undamped edge $k\ge1$ more closely
than the dark-mode distance, \eqref{eq:netpeak} reduces to
\begin{equation}\label{eq:netpeak-window}
\|S_{\ii\omega}^{-1}\|\ \asymp_I\ \frac{1}{\delta(\omega)+\omega^{-1/2}}
\ \asymp_I\ \min\{\delta(\omega)^{-1},\omega^{1/2}\} .
\end{equation}
Away from this window the simpler law \eqref{eq:netpeak-window} fails: near a pole of
the dissipative edge~0 with $\Delta\asymp1$ one has $\abs\Phi\to1$ and hence
$\|S_{\ii\omega}^{-1}\|\asymp1$ although $\delta\to0$.
At an undamped eigenvalue one has exactly $\Phi(\omega_n)=-P_{\omega_n}/\sin\theta_n$
and $S(\omega_n)=-\cot\theta_n$, so the quotient in \eqref{eq:netpeak-id} is
$\asymp\omega_n^{1/2}$ uniformly in $n$. The trial vector used for the lower
bound in \eqref{eq:netpeak-id} is constructed without reference to $A_0$, with
constants depending only on $\len_0,\dots,\len_N$, and the regime in which it is
used contains every undamped eigenvalue. Hence
$\norm{S_{\ii\omega_n}^{-1}}\gtrsim\omega_n^{1/2}$ for every $n$. It is this value,
not $\delta_n^{-1}$, that applies when $\delta_n\gtrsim\omega_n^{-1/2}$. The
matching upper bound is local, as stated in Corollary~\ref{cor:netglobal}.
\end{theorem}
\begin{proof}
Write $\theta=\omega\len_0$ and assume $\sin(\omega\len_k)\ne0$ for every $k$; the finitely
many poles are removed by continuity after discarding the corresponding modes.

\emph{Step 1: the resonant vector.} Let $z_0=(y_0,\ii\omega y_0)$ be the homogeneous
solution \eqref{eq:mode} with $q=1$. Since $\sum_{k\ge1}\cot^2(\omega\len_k)$ and $S^2$
are comparable up to a factor depending only on $N$, the definition of the $V$-norm gives
\begin{equation}\label{eq:znorm}
\|z_0\|_{X_1}\asymp\omega\big(1+\abs S\big).
\end{equation}
Its boundary mismatch for the node $(G_1,K_1)$ is
\begin{equation}\label{eq:Gz}
\mathcal G_\omega(z_0):=G_1z_0+P_\omega K_1z_0
=\omega\big[\ii(\cos\theta+S\sin\theta)+P_\omega(-\sin\theta+S\cos\theta)\big]
=\omega\Phi(\omega),
\end{equation}
by the computation leading to \eqref{eq:char}.

\emph{Step 2: reduction to a scalar quotient.} Denote by $L_1^{\max}$ the wave node of
Section~\ref{sec:network}, that is, $L_1$ on the domain $D(L_1)$ imposed by $V$ and the
Kirchhoff condition at the centre (no condition at the port $x=\len_0$), so that
$S_{\ii\omega}=\ii\omega-L_1^{\max}$ restricted to
$\Ker\mathcal G_\omega$. Let $A_0=L_1$ with the additional non-reflective condition
$v_0(\len_0)+y_0'(\len_0)=0$ be the boundary-damped wave generator of
Section~\ref{sec:network}; thus $D(A_0)\subset D(L_1^{\max})$. The boundary-damped
wave network is polynomially stable but \emph{not} exponentially stable
\cite{VZ}: for fixed constant-type lengths the eigenvalues have real parts
accumulating at $0$ (there is no spectral gap with a single damper and $N\ge2$).
By the resolvent criterion for exponential stability its resolvent is therefore
not uniformly bounded on $\ii\R$:
$\sup_{\omega\in\R}\norm{(\ii\omega-A_0)^{-1}}=\infty$, while
$\ii\R\subset\rho(A_0)$ by \cite{VZ}. Hence $\ii\omega\in\rho(A_0)$ for every
$\omega$, but the bound for the particular solution
$z_p=(\ii\omega-A_0)^{-1}f$ can only be local:
$\|z_p\|_{X_1}\lesssim_I\|f\|_{X_1}$ on compact ranges of $\omega$.
The trace bound is
\begin{equation}\label{eq:Gzp}
\abs{\mathcal G_\omega(z_p)}\ \lesssim_I\ \|f\|_{X_1},
\end{equation}
with no factor $\omega$; the subscript records the dependence on the compact
frequency range. Indeed, taking the real part of
$\inner{(\ii\omega-A_0)z_p}{z_p}_{X_1}=\inner f{z_p}_{X_1}$ and using impedance
passivity together with the non-reflective condition
$v_0(\len_0)=-y_0'(\len_0)$ in $D(A_0)$ gives
\[
\abs{y_0'(\len_0)}^2=\abs{v_0(\len_0)}^2
=-\Rea\inner{A_0z_p}{z_p}_{X_1}
=\Rea\inner f{z_p}_{X_1}\lesssim_I\|f\|_{X_1}\|z_p\|_{X_1}
\lesssim_I\|f\|_{X_1}^2 .
\]
Since $\mathcal G_\omega(z_p)=v_0(\len_0)+P_\omega y_0'(\len_0)$ and
$\abs{P_\omega}\lesssim1$ on compact frequency ranges, \eqref{eq:Gzp} follows.
Adding $cz_0$ to $z_p$ preserves
the equation $(\ii\omega-L_1^{\max})z=f$ and the Kirchhoff condition, while changing the
node mismatch by $c\,\omega\Phi(\omega)$; this is the one-dimensional resonant freedom in
the fibre. Imposing $\mathcal G_\omega(z)=0$ gives
$c=-\mathcal G_\omega(z_p)/(\omega\Phi(\omega))$. Combining with \eqref{eq:znorm}
and \eqref{eq:Gzp},
\[
\|S_{\ii\omega}^{-1}f\|\ \le\ \|z_p\|+|c|\,\|z_0\|\ \lesssim\
\Big(1+\frac{1+\abs S}{|\Phi|}\Big)\|f\|,
\]
which is the upper bound in \eqref{eq:netpeak-id}.
For the lower bound we construct an approximate kernel vector whose boundary mismatch is
cancelled by a controlled correction. Let $z_0=(y^0,\ii\omega y^0)$ be the homogeneous
solution \eqref{eq:mode} with
$q=1$, so that $\mathcal G_\omega(z_0)=\omega\Phi(\omega)$ by \eqref{eq:Gz}. Throughout
we work in the regime $\abs\Phi\le c_1(1+\abs S)$, where $c_1>0$ is small and depends only
on $\len_0,\dots,\len_N$; here the correction below is smaller than $z_0$ and the quotient
in \eqref{eq:netpeak} is large. Outside it the quotient is at most $c_1^{-1}$, and
on each compact interval $I$ avoiding the poles the map $\omega\mapsto
S_{\ii\omega}^{-1}$ is continuous and nowhere zero; hence
$\norm{S_{\ii\omega}^{-1}}\ge c_I>0$ on $I$. Enlarging the constants, which are
allowed to depend on $I$, gives the two-sided estimate there. (The operator
$S_{\ii\omega}=\ii\omega-L_1^{\max}$ is unbounded, so its operator norm is not used.)
Fix $\varepsilon\in(0,\len_0/4)$ and choose a real cut-off
$\eta\in C^\infty[0,\len_0]$ with $\eta=1$ on $[\len_0-\varepsilon,\len_0]$,
$\eta=0$ on $[0,\len_0-2\varepsilon]$, and $\abs{\eta'}+\abs{\eta''}\lesssim1$
(uniformly in $\omega$). Set
\begin{equation}\label{eq:cutoff}
\chi(x)=\eta(x)\cos\big(\omega(x-\len_0)\big),\qquad
\widetilde y_0=y^0_0+\ii\Phi\,\chi,\qquad
\widetilde y_k=y^0_k\ (k\ge1),\qquad
\widetilde z=(\widetilde y,\ii\omega\widetilde y).
\end{equation}
Since $\chi(0)=\chi'(0)=0$, the function $\widetilde y$ still belongs to $V$ and
satisfies the Kirchhoff condition at the centre and the Dirichlet conditions on the
edges $k\ge1$, so $\widetilde z\in D(L_1^{\max})$. At the port $\chi(\len_0)=1$ and
$\chi'(\len_0)=0$; hence, using $\mathcal G_\omega(z_0)=\omega\Phi$,
\begin{equation}\label{eq:cancel}
\mathcal G_\omega(\widetilde z)
=\ii\omega\widetilde y_0(\len_0)+P_\omega\widetilde y_0'(\len_0)
=\omega\Phi+\ii\omega(\ii\Phi)=0 .
\end{equation}
Thus $\widetilde z\in D(S_{\ii\omega})$, as required. Because $y^0$ solves the
homogeneous equation on every edge, the only residual comes from the correction:
\begin{equation}\label{eq:residual}
S_{\ii\omega}\widetilde z=\big(0,-\ii\Phi\,(\chi''+\omega^2\chi)\big).
\end{equation}
The function $\chi''+\omega^2\chi=\eta''\cos(\omega(x-\len_0))
-2\omega\eta'\sin(\omega(x-\len_0))$ is supported in the fixed interval
$[\len_0-2\varepsilon,\len_0-\varepsilon]$, where $\eta',\eta''$ are $O(1)$, so
$\|\chi''+\omega^2\chi\|_{L^2(0,\len_0)}\lesssim\omega$ and therefore
\begin{equation}\label{eq:res-bound}
\|S_{\ii\omega}\widetilde z\|_{X_1}\lesssim\omega\abs\Phi .
\end{equation}
On the other hand, by \eqref{eq:znorm},
$\|z_0\|_{X_1}\asymp\omega(1+\abs S)$, while the correction satisfies
$\|(\ii\Phi\chi,\ii\omega\ii\Phi\chi)\|_{X_1}\lesssim\omega\abs\Phi\le
C_\chi c_1\omega(1+\abs S)$ with $C_\chi$ depending only on $\eta$ and the lengths;
choosing $c_1$ small enough gives $\|\widetilde z\|_{X_1}\asymp\omega(1+\abs S)$.
Combining with \eqref{eq:res-bound},
\begin{equation}\label{eq:lower}
\|S_{\ii\omega}^{-1}\|\ \ge\ \frac{\|\widetilde z\|_{X_1}}
{\|S_{\ii\omega}\widetilde z\|_{X_1}}\ \gtrsim\ \frac{1+\abs S}{\abs\Phi},
\end{equation}
which is the reverse inequality in \eqref{eq:netpeak}. Together with the upper bound this
proves the first equivalence. The vector $z_0$ attains the optimal size $\asymp\omega$ of
the trace functional on $D(L_1^{\max})$, uniformly for $\omega$ in compact ranges.

\emph{Step 3: the two-term identity and the two-sided estimate.} Put
$\delta=\delta(\omega)$, $\Delta=\Delta(\omega)$ and $\theta=\omega\len_0$. Using
$K=S+\cot\theta$ and $\cot\theta\cdot\ii\sin\theta=\ii\cos\theta$,
\begin{align}
\Phi&=K[\ii\sin\theta+P_\omega\cos\theta]-\frac{P_\omega}{\sin\theta}\notag\\
&=S[\ii\sin\theta+P_\omega\cos\theta]+\ii\cos\theta
+P_\omega\frac{\cos^2\theta-1}{\sin\theta}\notag\\
&=S[\ii\sin\theta+P_\omega\cos\theta]+\ii\cos\theta-P_\omega\sin\theta .
\end{align}
Since $P_2(\ii\omega)=(1-\ii)/\sqrt{2\omega}+O(\omega^{-1})$ by \eqref{eq:P2}, both
$\Rea P_\omega$ and $-\Ima P_\omega$ are $\asymp\omega^{-1/2}$. Taking real and
imaginary parts in the last display therefore gives
\[
\abs\Phi\ \asymp\ \abs{S\sin\theta+\cos\theta}
+\omega^{-1/2}\abs{S\cos\theta-\sin\theta},
\]
uniformly for $\omega\ge1$ away from the poles of the cotangents: the $O(\omega^{-1})$
remainder in the expansion of $P_2(\ii\omega)$ is uniform in this range and is smaller
than the $O(\omega^{-1/2})$ leading term. This is \eqref{eq:netpeak}.

\emph{Step 4: the near-double-pole window.} Suppose $\Delta\ll\delta+\omega^{-1/2}$.
For $\len_k\asymp1$ and $\omega$ in compact ranges,
$\abs{\cot(\omega\len_k)}\asymp\dist(\omega,\pi\Z/\len_k)^{-1}$, so
$\abs S\asymp\Delta^{-1}\gg1$, while $\abs{\sin\theta}\asymp\delta$ and
$\abs{\cos\theta}\asymp1$. Hence
\[
\abs{S\sin\theta+\cos\theta}\asymp\Delta^{-1}\delta+1,
\qquad
\abs{S\cos\theta-\sin\theta}\asymp\Delta^{-1}.
\]
If $\delta\lesssim\omega^{-1/2}$, the window condition gives $\Delta\ll\omega^{-1/2}$ and
hence $\omega^{-1/2}\Delta^{-1}\gg1$; since $\Delta^{-1}\delta\le
\omega^{-1/2}\Delta^{-1}$, the second term dominates and
$\abs\Phi\asymp\omega^{-1/2}\Delta^{-1}$. If instead $\delta\gg\omega^{-1/2}$, then
$\Delta\ll\delta$, so $\Delta^{-1}\delta\gg1\ge\omega^{-1/2}\Delta^{-1}$ up to the
factor $\omega^{-1/2}\ll1$, and the first term dominates:
$\abs\Phi\asymp\Delta^{-1}\delta$. In both cases
\[
\abs\Phi\asymp\Delta^{-1}(\delta+\omega^{-1/2}),\qquad
\frac{1+\abs S}{\abs\Phi}\asymp\frac{\Delta^{-1}}{\Delta^{-1}(\delta+\omega^{-1/2})}
=\frac{1}{\delta+\omega^{-1/2}},
\]
which is \eqref{eq:netpeak-window}. The uncapped height $\delta^{-1}$ and the
capped height $\omega^{1/2}$ correspond to $\delta\gg\omega^{-1/2}$ and
$\delta\lesssim\omega^{-1/2}$, respectively.

\emph{Step 5: the edge-0 pole and the undamped eigenvalues.} If $\omega\to
m\pi/\len_0$ with $\Delta\asymp1$, then $\delta\to0$, $\sin\theta\to0$,
$\cos\theta\to(-1)^m$ and $\abs S=O(1)$; the identity of Step~3 gives
$\Phi\to\ii(-1)^m$, so $\abs\Phi\to1$ and $(1+\abs S)/\abs\Phi\asymp1$, whereas
$1/(\delta+\omega^{-1/2})\to\infty$. This shows that the reduction
\eqref{eq:netpeak-window} genuinely requires the window condition
\eqref{eq:window2}. At an undamped frequency, $K(\omega_n)=0$ gives
$S(\omega_n)=-\cot\theta_n$ and $\Phi(\omega_n)=-P_{\omega_n}/\sin\theta_n$;
substituting in \eqref{eq:netpeak-id},
\[
\frac{1+\abs S(\omega_n)}{\abs{\Phi(\omega_n)}}
\asymp\frac{1+\delta_n^{-1}}{\omega_n^{-1/2}\delta_n^{-1}}
\asymp\omega_n^{1/2},
\]
as claimed. The transition between the capped and uncapped heights in
\eqref{eq:netpeak-window} occurs at $\delta\sim\omega^{-1/2}$.
\end{proof}

\begin{corollary}[Lower bound at the undamped eigenvalues and local upper bound]
\label{cor:netglobal}
There is a constant $c>0$, depending only on $\len_0,\dots,\len_N$, such that
\begin{equation}\label{eq:netglobal-low}
\norm{S_{\ii\omega_n}^{-1}}\ \ge\ c\,\omega_n^{1/2},\qquad n\ge1 .
\end{equation}
For every compact interval $I\subset(0,\infty)$ away from the poles of the cotangents
there is a constant $C_I$ such that
\begin{equation}\label{eq:netglobal-up}
\|S_{\ii\omega}^{-1}\|\le C_I\,\omega^{1/2},\qquad \omega\in I ,
\end{equation}
and hence $\norm{S_{\ii\omega_n}^{-1}}\asymp_I\omega_n^{1/2}$ for the finitely many
$\omega_n\in I$. Thus the reduced inverse grows at least like $\omega^{1/2}$ along
the undamped eigenvalues, without any Diophantine assumption and without reference
to the window \eqref{eq:window2}; a matching global upper bound is not asserted.
We do not assert a constant independent of $I$: the constants obtained in the
proof pass through $\sup_{\omega\in I}\norm{(\ii\omega-A_0)^{-1}}$, which is
unbounded on $\ii\R$: the boundary-damped network is not exponentially stable
\cite{VZ} (the eigenvalue real parts accumulate at $0$), and by the resolvent
criterion exponential stability is equivalent to a bounded resolvent on $\ii\R$.
This leaves open whether a uniform constant exists; we do not establish one here.
\end{corollary}
\begin{proof}
For the lower bound, Step~5 of the proof of Theorem~\ref{thm:netpeak} gives,
uniformly in $n$,
\[
\frac{1+\abs{S(\omega_n)}}{\abs{\Phi(\omega_n)}}
=(1+\delta_n)\omega_n^{1/2}\asymp\omega_n^{1/2}.
\]
The trial vector of Step~2 yields
$\norm{S_{\ii\omega}^{-1}}\ge c_0(1+\abs S)/\abs\Phi$ whenever
$\abs\Phi\le c_1(1+\abs S)$, with $c_0,c_1$ depending only on the lengths; at
$\omega_n$ one has $\abs{\Phi(\omega_n)}\asymp\omega_n^{-1/2}\delta_n^{-1}\le
c_1(1+\abs{S(\omega_n)})$ for all large $n$, and the finitely many remaining modes
are absorbed into $c$. This proves \eqref{eq:netglobal-low}.

For the upper bound, write $a=S\sin\theta+\cos\theta$ and
$b=S\cos\theta-\sin\theta$, with $S=S(\omega)$ real. Then $a^2+b^2=S^2+1$, and
hence, for $\omega\ge1$,
\[
|a|+\omega^{-1/2}|b|
\ \ge\ \omega^{-1/2}\sqrt{a^2+b^2}
=\omega^{-1/2}\sqrt{S^2+1}
\ \ge\ \frac{\omega^{-1/2}}{\sqrt2}\,(1+|S|).
\]
Combining with \eqref{eq:netpeak} gives \eqref{eq:netglobal-up}; the constant is
finite on each compact $I$ because $\omega\mapsto(\ii\omega-A_0)^{-1}$ is continuous
there and $\abs{P_\omega}\lesssim1$, which are exactly the constants in
Theorem~\ref{thm:netpeak}.
\end{proof}

The cap in \eqref{eq:netpeak} is algebraic: it comes from $P_2$ rather than from a
non-degeneracy identity. At the undamped frequencies
$\Phi(\omega_n)=-P_2(\ii\omega_n)/\sin\theta_n$, so no cancellation occurs.

The arithmetic input is the Diophantine exponent
\[
\beta_{\mathrm{net}}=\limsup_{n\to\infty}\frac{-\log\delta_n}{\log n}.
\]
The cap is active at those near-double-pole frequencies for which
$\delta\lesssim\omega^{-1/2}$; in the window \eqref{eq:window2} the height is
$\omega^{1/2}$ there and $\delta^{-1}$ otherwise. We emphasise that
\eqref{eq:netpeak-window} is a \emph{local} statement in the window
\eqref{eq:window2}, with constants depending on the compact frequency range; the
Diophantine bound of Theorem~\ref{thm:ae} controls $\delta_n$ at the undamped
eigenvalues $\omega_n$, which are zeros of $K$ and need not lie in that window.
By Corollary~\ref{cor:netglobal}, however,
$\norm{S_{\ii\omega_n}^{-1}}\gtrsim\omega_n^{1/2}$ for every $n$: its peaks are not
sparse, since they occur at every undamped eigenvalue, and a matching upper bound is
available only on compact frequency ranges. We do not establish a transfer of this
growth to the full resolvent, whose formula contains the factor $H_\lambda$; we make
no comparability claim and do not improve the decay rate here. The rigorous global
statement remains Theorem~\ref{thm:ae}, $o(t^{-4/(4N-3)+\varepsilon'})$ for a.e.\
lengths (with $o(t^{-4/(4N-3)})$ under constant type, \cite[Cor.~4.6]{NPS}). A sharper rate would
require controlling the transfer, that is, estimating $H_\lambda$ and the trace
$K_1S_\lambda^{-1}$ in the resolvent formula; the arithmetic input is not the
obstruction for the reduced pencil.
This is why the network row of Table~\ref{tab:scheme} records the transfer exponent
rather than $\min\{\beta_{\rm net},\tfrac12\}$.

\section{Synthesis: feeding the network theory back into the models}\label{sec:synth}

For the Timoshenko system the synthesis gives a rate; for the network it gives only a
pointwise mechanism, for the reason explained below. For Timoshenko, Sections~\ref{sec:ae}
and~\ref{sec:peak} supply the two quantities required by Theorem~\ref{lem:peak}(b) to
turn a peak law into a decay rate: the Diophantine exponent and the cap. For the network
the two sections play a different role: Section~\ref{sec:ae} supplies the transfer input,
and Section~\ref{sec:peak} identifies the mechanism at the near-double-pole frequency.

Table~\ref{tab:scheme} records the correspondence. The Timoshenko row is read off from
Section~\ref{sec:timo}; the network row combines Theorems~\ref{thm:ae} and~\ref{thm:netpeak}.
Here $\Delta_n=\min_{0\le k\le N}\dist(\omega_n,\pi\Z/\len_k)$ is the distance from
$\omega_n$ to the adjacent Kirchhoff pole.

\begin{table}[htbp]
\centering
\caption{The quantities of the abstract scheme of Section~\ref{sec:abstract}
for the two models. For the Timoshenko system the peak law is global and Theorem~\ref{lem:peak}(b)
applies with $\gamma=\min\{\beta_*,2\}$; for the network the peak law \eqref{eq:netpeak-window}
is confined to the window \eqref{eq:window2}, and the rigorous global rate is the transfer
estimate of Theorem~\ref{thm:ae}. The baseline of Assumption~\ref{ass:base} comes from the
explicit envelope of Section~\ref{sec:timo}. For the network only part~(a) of
Theorem~\ref{lem:peak} is used, so no weight $W$ is needed.}
\label{tab:scheme}
\begin{tabular}{@{}llll@{}}
\toprule
 quantity & Timoshenko (Sect.~\ref{sec:timo}) & wave--heat network & source\\
\midrule
$\delta_n$     & $d_n$       & $\dist(\omega_n\len_0,\pi\Z)$ & \eqref{eq:timo-peak}, \eqref{eq:delta}\\
$\kappa_n$     & $n^{-2}$    & $\omega_n^{-1/2}$ & \S\ref{sec:timo}, \eqref{eq:P2}\\
$\beta$        & $\beta_*$   & $\le N-1+\varepsilon$ a.e. & \S\ref{sec:timo}, Thm~\ref{thm:ae}\\
global rate & $o(t^{-1/(\min\{\beta_*,2\}+\eta)})$ & $o(t^{-4/(4N-3)+\varepsilon'})$ & Thm~\ref{thm:ae}, \S\ref{sec:timo}\\
\bottomrule
\end{tabular}
\end{table}

\paragraph{Timoshenko system.} The phase computation $c^*\ne0$ of
Section~\ref{sec:timo} identifies the cap $\kappa=2$, while Dirichlet's theorem and the
Borel--Cantelli argument give $\beta_*=1+O(\varepsilon)$ for a.e.\ wave speed. Hence
$\gamma=\min\{\beta_*,2\}=1+O(\varepsilon)$ generically and $\gamma=2$ for a
Liouville speed (the cap saturates); this is exactly the rate quoted at the end of
Section~\ref{sec:timo}.

\paragraph{Wave--heat network.} The reduced characteristic scalar $\Phi$ of
\eqref{eq:char} has the splitting of Assumption~\ref{ass:split} with
\[
\Delta^{\mathrm{res}}=K(\omega)[\ii\sin\theta+P_\omega\cos\theta],\qquad
\Delta^{\mathrm{nr}}=-\frac{P_\omega}{\sin\theta},\qquad
\kappa_n=\abs{P_\omega}\asymp\omega_n^{-1/2},
\]
and with $\delta_n$ from \eqref{eq:delta}. At the undamped frequency $K(\omega_n)=0$
one has $\Delta^{\mathrm{res}}(\omega_n)=0$, so Assumption~\ref{ass:nocancel} is
automatic: the two contributions cannot cancel at leading order. In the scalar
reduction the adjugate is $1$, so Assumption~\ref{ass:adj} is immediate, and the
imaginary-axis counterpart of Assumption~\ref{ass:off} is supplied by the two-sided
estimate \eqref{eq:netpeak}. Thus Theorem~\ref{thm:netpeak} is the instance of part~(a) of
Theorem~\ref{lem:peak} in which the heat transfer function plays the role of the
non-resonant component, and Theorem~\ref{thm:ae} supplies the arithmetic input
$\beta_{\rm net}\le N-1+\varepsilon$ at the undamped eigenvalues. We emphasise that
\eqref{eq:netpeak} is an imaginary-axis statement; the complex-neighbourhood
hypothesis~\ref{ass:off} is not used for the network. The estimate is two-sided at
every real frequency, and in the near-double-pole window \eqref{eq:window2} it takes
the capped form $\min\{\delta^{-1},\omega^{1/2}\}$. By
Corollary~\ref{cor:netglobal} the reduced inverse grows at least like $\omega^{1/2}$
along the undamped eigenvalues, with a matching two-sided estimate on compact ranges,
but we do not establish a corresponding bound for the full resolvent, and the
Diophantine input of Theorem~\ref{thm:ae} controls a different set of frequencies. The global rate consequently remains the transfer estimate of
Theorem~\ref{thm:ae}, $o(t^{-4/(4N-3)+\varepsilon'})$ for a.e.\ lengths. The scalar
computation identifies the cap and the window in which it is active; it does not, by
itself, upgrade the rate.
The numerical tests in Section~\ref{sec:num} exhibit both the capped and uncapped
local heights.

\section{Numerical illustration}\label{sec:num}

We complement the theory by three tests: the arithmetic input, the reduced resolvent
profile, and a direct time-domain simulation of \eqref{eq:net}. The three tests are
deliberately at different levels: the first checks the Diophantine hypothesis of
Theorem~\ref{thm:ae} on a concrete length vector, the second checks the pointwise
estimate \eqref{eq:netpeak} of the reduced operator, and the third checks that the
coupling mechanism survives in the full evolution. The figures and data were produced by
the script \texttt{numerics.py}, available with the source files; all computations use
double precision.

\subsection{Diophantine input}

We take $\len_0=1$, $\len_1=\sqrt2$, $\len_2=\sqrt3$ (so $N=2$ and the theoretical
a.e.\ exponent is $N-1=1$). The poles of $K(\omega)=\sum_{k=0}^2\cot(\omega\len_k)$
are the points $m\pi/\len_k$, $m\ge1$; they are sorted, and on each interval
$(a,b)$ between consecutive poles the function $K$ is continuous and strictly
decreasing from $+\infty$ to $-\infty$, since
$K'(\omega)=-\sum_k\len_k\csc^2(\omega\len_k)<0$. Hence each interval contains
exactly one root, which we locate by the Brent method with tolerance $10^{-13}$,
evaluating $K$ at $a+10^{-9}$ and $b-10^{-9}$ to avoid the poles. This bracketing
is important: a root finder applied to $K$ without separating the poles can
converge to a pole, where $K$ changes sign by infinity rather than by continuity.
We compute the first $421$ roots this way. From each $\omega_n$ the dark-mode
distance is $\delta_n=\dist(\omega_n,\pi\Z)$, as in \eqref{eq:delta} with $\len_0=1$;
the finite-range exponent is $-\log\delta_n/\log n$.

\begin{figure}[htbp]
\centering
\includegraphics[width=\textwidth]{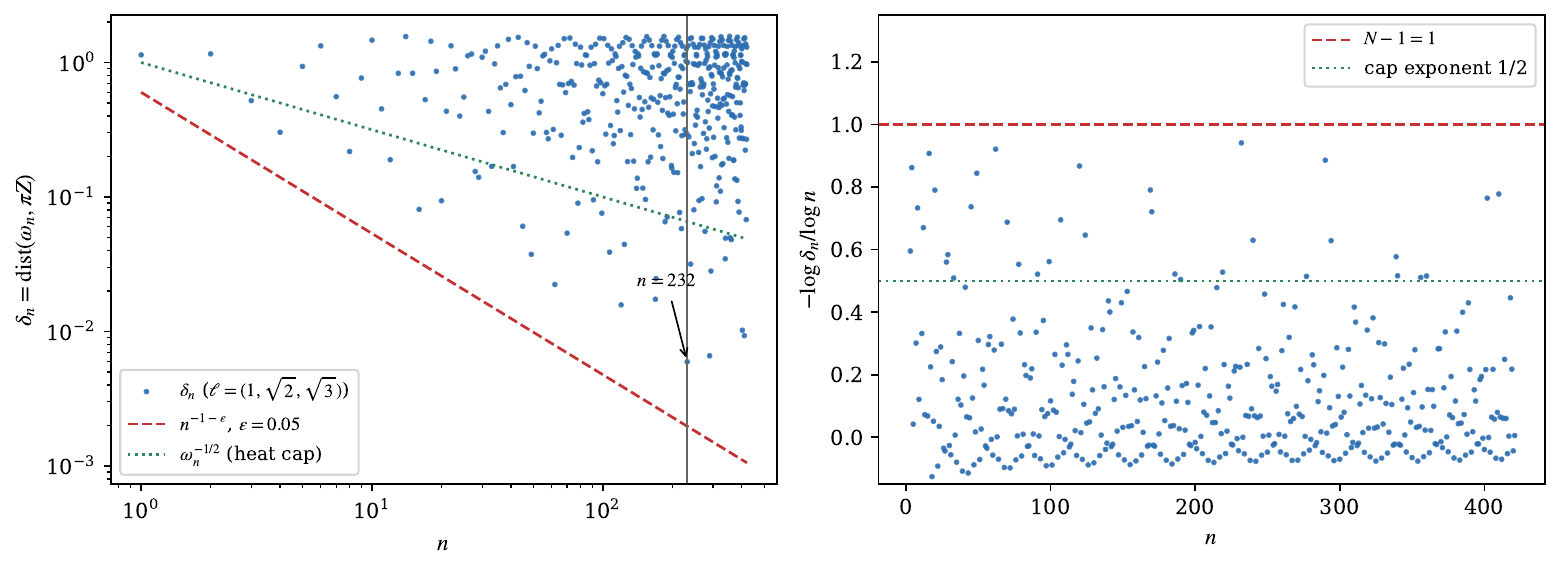}
\caption{Left: $\delta_n$ for $\len=(1,\sqrt2,\sqrt3)$ (dots), a constant multiple of
$n^{-1-\varepsilon}$ with $\varepsilon=0.05$ (dashed) and the heat-cap threshold
$\omega_n^{-1/2}$ (dotted). Right: the finite-range exponent $-\log\delta_n/\log n$;
the level $1=N-1$ is the uncapped exponent, while $1/2$ is the local scaling of
the reduced pencil, not a global exponent.}
\label{fig:delta}
\end{figure}

Table~\ref{tab:delta} lists the dark-mode distance \eqref{eq:delta} for
selected $n$; Figure~\ref{fig:delta} shows the whole range $n\le421$ together with the
a.e.\ lower bound and the cap threshold. Over this range the smallest value is
$\delta_{232}=5.95\times10^{-3}$, and the largest finite-range exponent
$-\log\delta_n/\log n$ is $0.941$, at the same index. These values are consistent with
the a.e.\ lower bound $\delta_n\gtrsim n^{-1-\varepsilon}$ for $N=2$. At the exceptional
index $\omega_{232}^{-1/2}=7.5\times10^{-2}$ exceeds $\delta_{232}$ by an order of
magnitude, so the cap can be active even for a generic length vector, but only at
isolated modes.

\begin{table}[htbp]
\centering
\caption{Dark-mode distance for $\len=(1,\sqrt2,\sqrt3)$.}
\label{tab:delta}
\begin{tabular}{@{}rrrr@{}}
\toprule
$n$ & $\omega_n$ & $\delta_n$ & $-\log\delta_n/\log n$\\
\midrule
20  & 15.61423672 & $9.37\times10^{-2}$ & 0.790\\
50  & 37.99720856 & $2.98\times10^{-1}$ & 0.309\\
100 & 75.98410582 & $5.86\times10^{-1}$ & 0.116\\
120 & 91.09044573 & $1.57\times10^{-2}$ & 0.867\\
232 & 175.93513391 & $5.95\times10^{-3}$ & 0.941\\
300 & 227.68651239 & $1.49\times10^{0}$ & $-0.070$\\
\bottomrule
\end{tabular}
\end{table}

The entry $n=300$ has $\delta_n>1$, so $\delta_n^{-1}<1$ and the uncapped branch
is inactive there; such modes are governed by the cap and do not produce a peak.
Likewise a negative finite-range exponent only means $\delta_n>1$ and carries no
information about the asymptotic exponent.

\subsection{The reduced resolvent at an exceptional mode}

We evaluate the reduced quotient of Theorem~\ref{thm:netpeak} directly, without
resolvent inversion. For a real frequency $\omega$ we compute the heat transfer
function from $P_2(\ii\omega)=\tanh z/z$ with $z=(\ii\omega)^{1/2}$ taken on the
principal branch, so that $\Rea z=\Ima z=(\omega/2)^{1/2}$; this is the value with
positive real part dictated by analyticity in the right half-plane. Then
$S(\omega)=\cot(\omega\sqrt2)+\cot(\omega\sqrt3)$,
$K(\omega)=\cot\omega+S(\omega)$, and
\[
\Phi(\omega)=K(\omega)\big(\ii\sin\omega+P_\omega\cos\omega\big)-P_\omega/\sin\omega
\]
are evaluated in double precision, and the quotient $(1+\abs S)/\abs\Phi$ is
compared with the two envelopes $\delta^{-1}$ and $\omega^{1/2}$.

\begin{figure}[htbp]
\centering
\includegraphics[width=.82\textwidth]{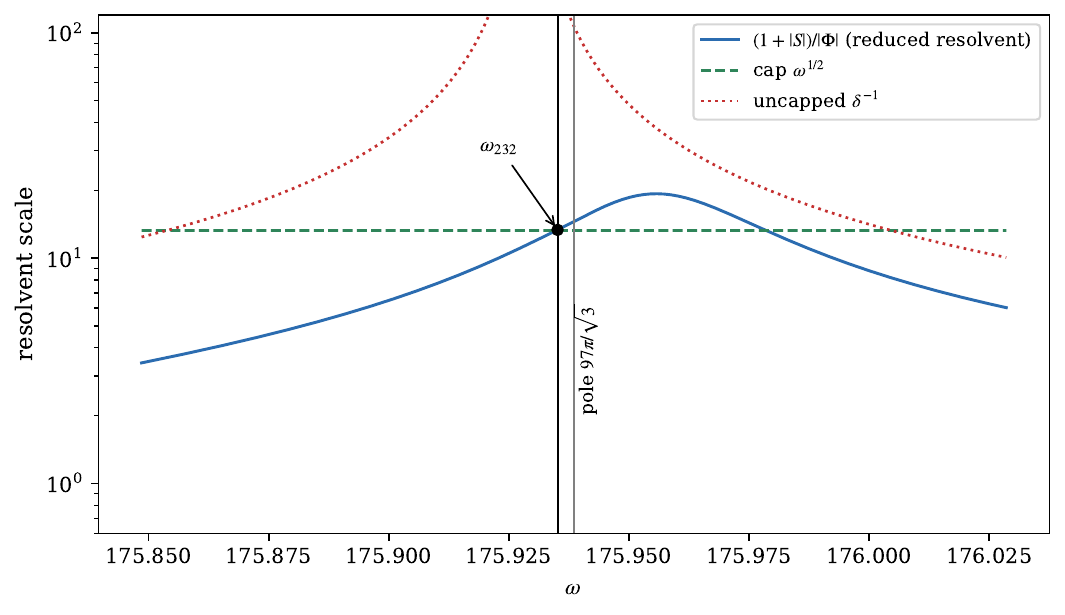}
\caption{The reduced resolvent quotient near the near-double pole adjacent to
$\omega_{232}$: actual quotient (solid), heat cap $\omega^{1/2}$ (dashed) and uncapped
envelope $\delta^{-1}$ (dotted). The vertical line marks $\omega_{232}$.}
\label{fig:peak}
\end{figure}

The exceptional mode $n=232$ lies next to the pole $97\pi/\sqrt3$ of the edge of
length $\sqrt3$. Figure~\ref{fig:peak} plots the reduced resolvent quotient
$(1+\abs S)/\abs\Phi$ of Theorem~\ref{thm:netpeak} around that pole, on a grid of
$3001$ points in $\omega\in[97\pi/\sqrt3-0.09,\,97\pi/\sqrt3+0.09]$ with the pole
itself excised, together with the uncapped envelope $\delta^{-1}$ and the cap
$\omega^{1/2}$. At $\omega_{232}=175.93513391$ one finds
$(1+\abs S)/\abs\Phi\approx13$, while the uncapped value
$\delta_{232}^{-1}\approx168$ is an order of magnitude larger: the heat transfer
function caps the peak exactly as predicted by \eqref{eq:netpeak}. The value
$\omega_{232}^{-1/2}=7.5\times10^{-2}$ of the cap threshold exceeds
$\delta_{232}=5.95\times10^{-3}$ by more than an order of magnitude, so this mode
lies deep in the capped regime and the agreement is not accidental. Since
$\omega_{232}$ is an undamped eigenvalue, the value $\asymp\omega_{232}^{1/2}$ is the
one predicted by the eigenvalue evaluation in Theorem~\ref{thm:netpeak}; the
near-double-pole reduction \eqref{eq:netpeak-window} gives the same value here
because $\delta_{232}\ll\omega_{232}^{-1/2}$, so this single mode does not
distinguish the two formulas. This is a test
of the reduced scalar model of Section~\ref{sec:peak}, including the correct
coupling position of the heat equation: had the heat port been placed at the
Kirchhoff centre, the characteristic function and hence the quotient would be
different.

\subsection{Direct simulation of the coupled PDE}

The reduced computation above tests the harmonic reduction, but not the full evolution
system. We therefore also solve \eqref{eq:net} directly. Let $h_k=\len_k/M_k$ and
$h_h=1/M_h$ be the spatial steps on the wave edges and on the heat edge, and let
$\Delta t$ be the time step. Writing $y_{k}^{n}$ and $v_{k}^{n}$ for the displacement
and velocity vectors of edge $k$ at time $t_n=n\Delta t$, and $w^n$ for the heat
profile, the scheme is as follows.

\begin{itemize}
\item \emph{Wave interior.} A velocity--Verlet (equivalent to the explicit Newmark
      scheme with parameters $\gamma=\tfrac12$, $\beta=\tfrac14$) updates
      $y_{k,j}^{n+1}=y_{k,j}^n+\Delta t\,v_{k,j}^n+\tfrac12\Delta t^2 a_{k,j}^n$ and
      $v_{k,j}^{n+1}=v_{k,j}^n+\tfrac12\Delta t(a_{k,j}^n+a_{k,j}^{n+1})$, with
      $a_{k,j}^n=(y_{k,j+1}^n-2y_{k,j}^n+y_{k,j-1}^n)/h_k^2$ on interior nodes.
\item \emph{Kirchhoff centre.} Continuity at $x=0$ gives a common value
      $u^n$ at the three inner nodes, obtained from the compatibility condition
      $\sum_{k=0}^2 y_k'(0^+)=0$ by one-sided differences:
      $u^n=\big(\sum_k(4y_{k,1}^n-y_{k,2}^n)/(2h_k)\big)\big/\big(\sum_k 3/(2h_k)\big)$.
      The velocity at the centre is updated by the time derivative of the same formula.
\item \emph{Dissipative port.} At $x=\len_0$ the transmission conditions
      $y_0(\len_0,t)=w(0,t)$ and $y_{0,t}(\len_0,t)=w_x(0,t)$ are imposed
      semi-implicitly: the endpoint displacement is advanced by
      $y_{0,M_0}^{n+1}=y_{0,M_0}^n+\Delta t\,w_0^n$, and its velocity is set to
      $w_0^{n+1}$. The port slope needed by the heat equation is approximated by
      the second-order one-sided formula
      $y_0'(\len_0)\approx(3y_{0,M_0}-4y_{0,M_0-1}+y_{0,M_0-2})/(2h_0)$.
\item \emph{Heat equation.} A Crank--Nicolson step advances $w$ on
      $j=0,\dots,M_h-1$, with a Neumann ghost point at $j=-1$ eliminated via
      $(w_1-w_{-1})/(2h_h)=y_0'(\len_0)$ and the Dirichlet condition $w_{M_h}=0$.
      The resulting tridiagonal system is solved by the Thomas algorithm.
\end{itemize}

The initial data are
$y_0(x,0)=\sin(\pi x/2)$, $y_k(x,0)=-\len_k\sin(\pi x/\len_k)/(4\len_0)$ for
$k=1,2$, and $w(x,0)=0$, with all velocities zero; they satisfy the Kirchhoff
condition and $y_{0,t}(\len_0,0)=w_x(0,0)=0$, so no boundary layer is injected at
$t=0$. The discrete energy is the trapezoidal sum of $v_k^2+\abs{y_k'}^2$ on the
wave edges and $w^2$ on the heat edge, with one-sided differences at the end
points. Grid sizes are $M=(120,170,208)$ and $M_h=200$, with
$\Delta t=0.25\min_k h_k\approx2.08\times10^{-3}$ (well inside the explicit CFL
limit for the wave edges), integrated to $t=400$; snapshots are recorded at
$t=0,50,150,350$.

\begin{figure}[htbp]
\centering
\includegraphics[width=\textwidth]{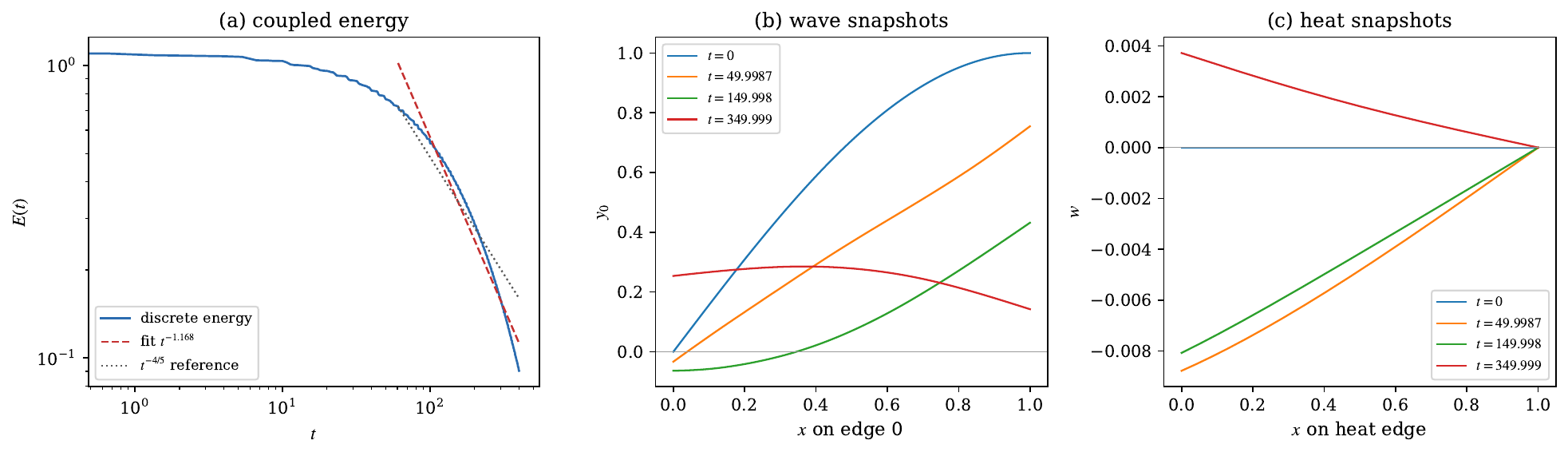}
\caption{Time-domain simulation of \eqref{eq:net} with
$\len=(1,\sqrt2,\sqrt3)$: (a) discrete energy with fitted slope and a $t^{-4/5}$
reference slope (the $N=2$ transfer exponent up to an arbitrarily small loss);
(b) snapshots of $y_0$; (c) snapshots of $w$.}
\label{fig:pde}
\end{figure}

Figure~\ref{fig:pde}(a) shows the discrete energy on log--log axes; a least-squares fit
over $t\in[60,400]$ gives a slope $-1.17$, close to but not identical with either
of the exponents of Section~\ref{sec:synth}. Table~\ref{tab:energy} records selected
values. This is a qualitative illustration, not a rate test: the grid resolves only
frequencies up to $O(10^2)$,
whereas the peak law concerns the high-frequency limit, and the smooth initial data
weight low modes; a mesh-refinement check at $t=40$ further showed that the
discretisation is only first-order accurate at the port, so the fitted slope carries
a discretisation error of the same order. These limitations do not affect the two
pointwise tests above, which are performed on the exact scalar reductions. Panels
(b) and (c) show the wave edge~0 and the heat profile at the four record times;
the transfer of energy from the wave edge into the heat edge is visible. The
quantitative peak-law test remains the resolvent computation of
Figure~\ref{fig:peak}.

\begin{table}[htbp]
\centering
\caption{Discrete energy of \eqref{eq:net} with $\len=(1,\sqrt2,\sqrt3)$.}
\label{tab:energy}
\begin{tabular}{@{}rrrrrr@{}}
\toprule
$t$ & 10 & 60 & 150 & 250 & 400\\
\midrule
$E(t)$ & 1.035 & $7.26\times10^{-1}$ & $3.95\times10^{-1}$ &
$2.11\times10^{-1}$ & $9.04\times10^{-2}$\\
\bottomrule
\end{tabular}
\end{table}

\section{Concluding remarks}

We have improved the resolvent bound for the Timoshenko system and the reduced
resolvent of the wave--heat network, without changing the worst-case coupling estimate
\eqref{eq:NPS-bound} or the semigroup--resolvent duality.
The weighted resolvent theorem is stated for an operator pencil on an arbitrary port
space, with no commutativity between the weight and the generator; the determinant
criterion and the two models are recovered as special cases, and an infinite-port
example with non-normal coupling illustrates the generality. It also gives a
self-contained derivation of the Timoshenko peak law, including the Fourier matrix and
the Diophantine input. For wave--heat networks we have obtained a generic version of the
constant-type hypothesis, the scalar characteristic equation \eqref{eq:char}, the
pointwise peak law \eqref{eq:netpeak}, the lower bound
$\norm{S_{\ii\omega_n}^{-1}}\gtrsim\omega_n^{1/2}$ at undamped eigenvalues and the
matching local two-sided estimate (Corollary~\ref{cor:netglobal}).
Section~\ref{sec:synth} combines these
model-specific inputs with the abstract theorem: it gives a decay rate for the
Timoshenko system and a pointwise mechanism for the network, whose global rate remains
the transfer estimate of Theorem~\ref{thm:ae}. In the network the cap comes from the
algebraic decay of $P_2(\ii\omega)$ and needs no non-degeneracy identity, unlike the
Timoshenko constant $c^*$.

The numerical tests concern the Diophantine input, the reduced resolvent at an exceptional
mode, and the full coupled PDE in the time domain. The last confirms the qualitative
mechanism but cannot resolve the high-frequency asymptotics on a finite grid. A sharper
test would require a modal computation of the full resolvent at the exceptional modes, and
an extension of the peak law to networks with several dissipative ports. The a.e.\ result
of Theorem~\ref{thm:ae} supplies the transfer input in the uncapped case.

This leaves a concrete open problem. The growth
$\norm{S_{\ii\omega_n}^{-1}}\gtrsim\omega_n^{1/2}$ is a property of the reduced pencil;
whether $\norm{(\ii\omega-A)^{-1}}$ is comparable to $\norm{S_{\ii\omega}^{-1}}$ for the
wave--heat network, and hence whether the reduced peak law transfers to a sharper global
resolvent rate, remains open. Settling this would require a uniform two-sided estimate on
the factor $H_\lambda$ in the resolvent formula.

\section*{Data availability}
The script \texttt{numerics.py}, the figures \texttt{fig\_delta.pdf},
\texttt{fig\_peak.pdf} and \texttt{fig\_pde.pdf}, and the numerical data
\texttt{numerics\_data.txt} supporting Section~\ref{sec:num} are available from the
author on reasonable request.

\section*{Declarations}
Funding: this work is supported by NSFC (12671232). Competing interests: the author
declares none. AI-assisted tools were used for language editing and code generation;
the author checked all mathematical statements and takes full
responsibility for the content.


\begin{thebibliography}{99}

\bibitem{NPS}
S.~Nicaise, L.~Paunonen, and D.~Seifert.
\newblock Stability of abstract coupled systems.
\newblock {\em Journal of Functional Analysis}, 289(2):110909, 2025.
\newblock DOI: 10.1016/j.jfa.2025.110909.

\bibitem{VZ}
J.~Valein and E.~Zuazua.
\newblock Stabilization of the wave equation on {1-D} networks.
\newblock {\em SIAM Journal on Control and Optimization}, 48(4):2771--2797, 2009.

\bibitem{JDE}
E.~H.~Gomes Tavares, B.~M.~R.~Calsavara, A.~Guimar{\~a}es, and J.-Y.~Yuan.
\newblock Geometric influence of memory kernels on the stabilization of a
thermoviscoelastic {Timoshenko} system.
\newblock {\em Journal of Differential Equations}, 489:114866, 2027.

\bibitem{Khinchin}
A.~Ya.~Khinchin.
\newblock {\em Continued Fractions}.
\newblock University of Chicago Press, Chicago, 1964.

\bibitem{HardyWright}
G.~H.~Hardy and E.~M.~Wright.
\newblock {\em An Introduction to the Theory of Numbers}.
\newblock Oxford University Press, Oxford, sixth edition, 2008.

\bibitem{BorichevTomilov}
A.~Borichev and Yu.~Tomilov.
\newblock Optimal polynomial decay of functions and operator semigroups.
\newblock {\em Mathematische Annalen}, 347(2):455--478, 2010.

\bibitem{BattyDuyckaerts}
C.~J.~K.~Batty and T.~Duyckaerts.
\newblock Non-uniform stability for bounded semi-groups on {Banach} spaces.
\newblock {\em Journal of Evolution Equations}, 8(4):765--780, 2008.

\bibitem{ArendtBatty}
W.~Arendt and C.~J.~K.~Batty.
\newblock Tauberian theorems and stability of one-parameter semigroups.
\newblock {\em Transactions of the American Mathematical Society}, 306(2):837--852, 1988.

\bibitem{BattyChillTomilov}
C.~J.~K.~Batty, R.~Chill, and Yu.~Tomilov.
\newblock Fine scales of decay of operator semigroups.
\newblock {\em Journal of the European Mathematical Society}, 18(4):853--929, 2016.

\bibitem{Rozendaal}
J.~Rozendaal, D.~Seifert, and R.~Stahn.
\newblock Optimal rates of decay for operator semigroups on {Hilbert} spaces.
\newblock {\em Advances in Mathematics}, 346:359--388, 2019.

\bibitem{ChillPaunonenSeifertTomilov}
R.~Chill, L.~Paunonen, D.~Seifert, R.~Stahn, and Yu.~Tomilov.
\newblock Non-uniform stability of damped contraction semigroups.
\newblock {\em Analysis \& PDE}, 16(5):1089--1132, 2023.

\bibitem{EngelNagel}
K.-J.~Engel and R.~Nagel.
\newblock {\em One-Parameter Semigroups for Linear Evolution Equations}.
\newblock Springer, New York, 2000.

\bibitem{Salamon}
D.~Salamon.
\newblock Infinite-dimensional linear systems with unbounded control and observation: a
functional analytic approach.
\newblock {\em Transactions of the American Mathematical Society}, 300(2):383--431, 1987.

\bibitem{Staffans}
O.~J.~Staffans.
\newblock {\em Well-Posed Linear Systems}.
\newblock Cambridge University Press, Cambridge, 2005.

\bibitem{MalinenStaffans}
J.~Malinen and O.~J.~Staffans.
\newblock Impedance passive and conservative boundary control systems.
\newblock {\em Complex Analysis and Operator Theory}, 1(2):279--300, 2007.

\bibitem{AaltoMalinen}
A.~Aalto and J.~Malinen.
\newblock Compositions of passive boundary control systems.
\newblock {\em Mathematical Control and Related Fields}, 3(1):1--19, 2013.

\bibitem{BattyPaunonenSeifert1D}
C.~J.~K.~Batty, L.~Paunonen, and D.~Seifert.
\newblock Optimal energy decay in a one-dimensional coupled wave--heat system.
\newblock {\em Journal of Evolution Equations}, 16(3):649--664, 2016.

\bibitem{Duyckaerts}
T.~Duyckaerts.
\newblock Optimal decay rates of the energy of a hyperbolic--parabolic system coupled by an
interface.
\newblock {\em Asymptotic Analysis}, 51(1):17--45, 2007.

\bibitem{ZhangZuazua2004}
X.~Zhang and E.~Zuazua.
\newblock Polynomial decay and control of a {1-D} hyperbolic--parabolic coupled system.
\newblock {\em Journal of Differential Equations}, 204(2):380--438, 2004.

\bibitem{ZhangZuazua2007}
X.~Zhang and E.~Zuazua.
\newblock Long-time behavior of a coupled heat--wave system arising in fluid--structure interaction.
\newblock {\em Archive for Rational Mechanics and Analysis}, 184(1):49--120, 2007.

\bibitem{LiWang2024}
Y.-F.~Li and Y.~Wang.
\newblock Sharp polynomial decay rate of multi-link hyperbolic--parabolic systems with
different network configurations.
\newblock {\em Evolution Equations and Control Theory}, 13(1):12--25, 2024.

\bibitem{DagerZuazua}
R.~D{\'a}ger and E.~Zuazua.
\newblock {\em Wave Propagation, Observation and Control in {1-D} Flexible
Multi-structures}.
\newblock Volume 50 of Math{\'e}matiques \& Applications. Springer, Berlin, 2006.

\bibitem{AmmariJellouli}
K.~Ammari and M.~Jellouli.
\newblock Stabilization of star-shaped networks of strings.
\newblock {\em Differential and Integral Equations}, 17(11--12):1395--1410, 2004.

\bibitem{HanZuazua}
Z.-J.~Han and E.~Zuazua.
\newblock Decay rates for {1-D} heat-wave planar networks.
\newblock {\em Networks and Heterogeneous Media}, 11(4):655--692, 2016.

\bibitem{Timoshenko1921}
S.~P.~Timoshenko.
\newblock On the correction for shear of the differential equation for transverse
vibrations of prismatic bars.
\newblock {\em The London, Edinburgh, and Dublin Philosophical Magazine and Journal of
Science}, 41(245):744--746, 1921.

\bibitem{Dafermos}
C.~M.~Dafermos.
\newblock Asymptotic stability in viscoelasticity.
\newblock {\em Archive for Rational Mechanics and Analysis}, 37(4):297--308, 1970.

\bibitem{Pata2009}
V.~Pata.
\newblock Stability and exponential stability in linear viscoelasticity.
\newblock {\em Milan Journal of Mathematics}, 77:333--360, 2009.

\bibitem{ChepyzhovPata}
V.~V.~Chepyzhov and V.~Pata.
\newblock Some remarks on stability of semigroups arising from linear viscoelasticity.
\newblock {\em Asymptotic Analysis}, 46(3--4):251--273, 2006.

\end{thebibliography}
\end{document}